\documentclass{amsart}
\usepackage{amsmath,amssymb,amsthm,bm,mathrsfs,tikz,shuffle,tikz-cd,enumitem}
\usepackage[hidelinks]{hyperref}

\allowdisplaybreaks
\numberwithin{equation}{section}

\newtheorem{theorem}{Theorem}[section]
\newtheorem{proposition}[theorem]{Proposition}
\newtheorem{lemma}[theorem]{Lemma}
\theoremstyle{definition}
\newtheorem{definition}[theorem]{Definition}
\theoremstyle{remark}

\theoremstyle{plain}

\newcommand{\Reg}{\operatorname{Reg}}
\newcommand{\rev}{\operatorname{rev}}
\newcommand{\wt}{\operatorname{wt}}
\newcommand{\ev}{\operatorname{ev}}
\newcommand{\doubledecker}[2]{{}^{#1}_{#2}}

\title{Elliptic multiple zeta values of length three in even weight}
\author{Taichi Katayama}
\address{Graduate School of Mathematics, Nagoya University,
Furo-cho, Chikusa-ku, Nagoya, 464-8602, Japan}
\email{taichi.katayama.e6@math.nagoya-u.ac.jp}
\date{December 14, 2026}
\begin{document}
\begin{abstract}
We determine the dimension of the space spanned by $A$-elliptic
multiple zeta values of length three modulo those of smaller length,
for every even weight.
\end{abstract}

\maketitle
\tableofcontents
\section{Introduction}
{
The Knizhnik--Zamolodchikov--Bernard (KZB) equations arose in
Bernard's study of the Wess--Zumino--Witten model on Riemann
surfaces~\cite{B1,B2}. Calaque, Enriquez and Etingof~\cite{CEE}
constructed a universal version of the KZB connection in genus one.
The monodromy of this connection gives rise to a family of
elliptic associators studied by Enriquez~\cite{E1}.
In subsequent work, Enriquez~\cite{E2} introduced
\emph{elliptic multiple zeta values} as coefficients of
these associators.
These values admit representations as iterated integrals
on the family of punctured elliptic curves
\[
 \left((\mathbb C/\Lambda_\tau)\setminus\{0\}\right)_{\tau\in\mathfrak h},
 \qquad
 \Lambda_\tau=\mathbb Z+\mathbb Z\tau,\qquad
 \mathfrak h=\{\tau\in\mathbb C\mid\operatorname{Im}\tau>0\}.
\]
Enriquez~\cite{E2} considered two paths of integration,
the $A$- and $B$-cycles represented by the line segments
from $0$ to $1$ and from $0$ to $\tau$, respectively.
In this paper, we consider the \emph{$A$-elliptic multiple
zeta values}, which correspond to the $A$-cycle.
For an index
$\bm{k}=(k_1,\ldots,k_r)$ of nonnegative integers, they are given by
\[
 I^A(\bm{k};\tau)=
 \int_{0<t_1<\cdots<t_r<1}
 f_\tau^{(k_1)}(t_1)\,dt_1\cdots f_\tau^{(k_r)}(t_r)\,dt_r,
\]
where the functions $f_\tau^{(k)}$ are the Laurent coefficients of the
Eisenstein--Kronecker series
\[
 F_\tau\!\left(\doubledecker{\alpha}{z}\right)
 =\frac{\theta_\tau'(0)\theta_\tau(z+\alpha)}
        {\theta_\tau(z)\theta_\tau(\alpha)}
 =\sum_{k\geq0}f_\tau^{(k)}(z)\alpha^{k-1}.
\]
Here $\theta_\tau$ is the odd Jacobi theta function defined by
\[
 \theta_\tau(z):=\sum_{m\in\mathbb Z}(-1)^m
 \exp\!\left(\pi i\tau\left(m+\tfrac12\right)^2
          +2\pi i\left(m+\tfrac12\right)z\right).
\]
For $r\geq1$, the integral converges if $k_1\ne1$ and $k_r\ne1$.
If $k_1=1$ or $k_r=1$, we regularize it as in Subsection~\ref{subsec:integrals}.
We put $I^A(\emptyset;\tau)=1$.

We regard $I^A(\bm{k};\tau)$ as a function of $\tau\in\mathfrak h$.
We call $|\bm{k}|=r$ and $\wt(\bm{k})=k_1+\cdots+k_r$ the
\emph{length} and the \emph{weight} of $\bm{k}$, respectively.
}
For $N,r\geq0$, put
\[
 E_N^{\leq r}:=
 \bigl\langle I^A(\bm{k};\tau)\mid \wt(\bm{k})=N,\ |\bm{k}|\leq r
 \bigr\rangle_{\mathbb Q},
\]
and, for $r\geq1$, write
\[
 D_N^r:=
 \dim_{\mathbb Q}
 \bigl(E_N^{\leq r}/E_N^{\leq r-1}\bigr).
\]

{
Matthes determined $D_N^2$ for all weights
\cite[Theorem~3.7]{Mat17} and $D_N^3$ for odd weights
\cite[Theorem~4.7.1]{M1}.
Our main result is the following formula for $D_N^3$
for even weights, which was also obtained
independently by Cao, Li and Zhou~\cite{CLZ26b}.
}

\begin{theorem}
\label{thm:all-even-closed-dimension}
For every $n\geq0$, we have
\[
 D_{2n}^3=
 \left\lfloor\frac{(n-1)^2}{4}\right\rfloor+
 \left\lceil\frac{4n}{3}\right\rceil.
\]
\end{theorem}
{
Matthes~\cite{Mat17} used the Fay and shuffle relations among
elliptic multiple zeta values to obtain an upper bound for $D_N^2$
(see also~\cite{HST26} for the polynomial part of the
Fay-shuffle space of length two).
The same approach in length three and even weight gives
an upper bound for $D_{2n}^3$ in terms of the dimension of
the corresponding Fay-shuffle space $\mathrm{FSh}_3(2n)$
of Laurent polynomials.
Cao, Li and Zhou used representation theory in their previous
paper~\cite[Theorem~0.3]{CLZ26} to compute the Hilbert series
\[
 \sum_{n\geq0}\dim_{\mathbb Q}\mathrm{FSh}_3(2n)\,q^{2n}.
\]
The coefficient of $q^{2n}$ in this series is the right-hand
side of Theorem~\ref{thm:all-even-closed-dimension}.
In Section~\ref{sec:length-three-lower}, we give an independent
computation of these dimensions by studying the image and kernel
of a residue map on $\mathrm{FSh}_3(2n)$.

To show that this upper bound is attained, we construct a subspace
$\mathcal G_{2n}$ of $\mathrm{FSh}_3(2n)$ by extracting coefficients
of iterated Eisenstein integrals of length two from the generating
series of length-three $A$-elliptic multiple zeta values.
The linear independence of these integrals implies that
$\dim_{\mathbb Q}\mathcal G_{2n}$ is a lower bound for $D_{2n}^3$.
Combining the two bounds, we obtain
\[
 \dim_{\mathbb Q}\mathcal G_{2n}\leq D_{2n}^3
 \leq\dim_{\mathbb Q}\mathrm{FSh}_3(2n).
\]
We prove equality by showing that
$\mathcal G_{2n}=\mathrm{FSh}_3(2n)$.

In Section~\ref{sec:paths}, we compare iterated integrals along two
paths to derive a functional equation for elliptic multiple
polylogarithms in two variables. Taking regularized limits yields
relations among $A$-elliptic multiple zeta values.
In Section~\ref{sec:dimension}, we combine these relations with the
shuffle relations to obtain the upper bound. 
In Section~\ref{sec:length-three-lower}, we establish the lower
bound and prove the dimension formula.
}
\section{Relations for two-variable elliptic multiple polylogarithms}
\label{sec:paths}
In this section, we study elliptic multiple polylogarithms in two
variables $z,w$ ($0<w<z<1$). We first integrate their differential
formula along two paths to obtain Theorem~\ref{thm:functional}.
In Subsection~\ref{sec:corner}, we specialize this identity to
derive relations among elliptic multiple zeta values
(Theorem~\ref{thm:relation}).

\subsection{Elliptic iterated integrals}
{
\label{subsec:integrals}
Fix $\tau\in\mathfrak h$. The Laurent coefficients
$f_\tau^{(k)}$ of the Eisenstein--Kronecker series defined in the
introduction are holomorphic on $\mathbb C\setminus\Lambda_\tau$
and satisfy (cf.~\cite[\S3]{Z})
\[
 f_\tau^{(0)}(z)=1,\qquad
 f_\tau^{(k)}(-z)=(-1)^k f_\tau^{(k)}(z),\qquad
 f_\tau^{(k)}(z+1)=f_\tau^{(k)}(z).
\]
Moreover, $f_\tau^{(k)}(z)-\delta_{k,1}/z$ is holomorphic at $z=0$.
}

We use the Fay identity in the following form:
\begin{equation}
\label{eq:fay}
\begin{aligned}
 F_\tau\!\left(\doubledecker{\alpha}{z_1}\right)
 F_\tau\!\left(\doubledecker{\beta}{z_2}\right)
 &=
 F_\tau\!\left(\doubledecker{\alpha+\beta}{z_1}\right)
 F_\tau\!\left(\doubledecker{\beta}{z_2-z_1}\right)+
 F_\tau\!\left(\doubledecker{\alpha+\beta}{z_2}\right)
 F_\tau\!\left(\doubledecker{\alpha}{z_1-z_2}\right).
\end{aligned}
\end{equation}
\begin{definition}
\label{def:reg}
For $x>0$, put
\[
 \ell_x:=\log(-2\pi i x)=\log x+\kappa,\qquad
 \kappa:=\log(2\pi)-\pi i/2.
\]
Suppose that, as $x\to0$,
\begin{equation}
 h(x)=H(\log x)+O\bigl(x^\alpha(1+|\log x|)^M\bigr),
 \qquad \alpha,M>0,\quad H\in\mathbb C[T].
 \label{eq:regularization}
\end{equation}
{
The polynomial $H$ is unique. For $c\in\{0,\kappa\}$, put
\[
 \Reg^{(c)}_{x\to0}h:=H(-c).
\]
Thus $\Reg^{(0)}$ and $\Reg^{(\kappa)}$ extract the constant terms
in $\log x$ and $\ell_x$, respectively. Both are multiplicative,
since the polynomial part of a product is the product of the
polynomial parts.
}
\end{definition}

\begin{definition}
\label{def:integrals}
Let $u<v$ be real, and let $\omega_1,\ldots,\omega_r$ be meromorphic
one-forms on a complex neighborhood of $[u,v]$, with no poles in
$(u,v)$ and at most simple poles at its endpoints. Set
\begin{equation}
 I_{u,v}[\omega_1|\cdots|\omega_r]
 :=\Reg^{(\kappa)}_{\epsilon_0\to0}\Reg^{(\kappa)}_{\epsilon_1\to0}
 \int_{u+\epsilon_0<t_1<\cdots<t_r<v-\epsilon_1}
 \omega_1(t_1)\cdots\omega_r(t_r).
 \label{eq:iterated-integral}
\end{equation}
Here $\epsilon_0,\epsilon_1>0$, and the empty integral is defined to be $1$.
We write $I^{(0)}_{u,v}$ when $\Reg^{(0)}$ is used at both endpoints.
\end{definition}

{
In particular, for $\bm{k}=(k_1,\ldots,k_r)$ we define the
\emph{$A$-elliptic multiple zeta value} by
\[
 I^A(\bm{k};\tau):=
 I_{0,1}\!\left[f_\tau^{(k_1)}(t)\,dt\mid\cdots\mid f_\tau^{(k_r)}(t)\,dt\right].
\]
This definition agrees with that of Matthes~\cite[Definition~3.1.2]{M1}.
Replacing $I_{0,1}$ by $I^{(0)}_{0,1}$ gives the coefficient of
$x_1^{k_1-1}\cdots x_r^{k_r-1}$ in Enriquez's generating series
$I_{x_1,\ldots,x_r}(\tau)$~\cite[Definition~2.6]{E2}.
}

{
Let $W=x_1\cdots x_r$ be a word in the letters $a_k,b_k$ $(k\geq0)$.
We denote the empty word by $1$. For each $i$, write
$x_i\in\{a_{k_i},b_{k_i}\}$ and put
}
\[
 \eta_i=
 \begin{cases}
  0,&x_i=a_{k_i},\\
  1,&x_i=b_{k_i}.
 \end{cases}
\]
{We set}
\[
 |W|=r,\qquad
 \wt(W)=\sum_{i=1}^r k_i,\qquad
 \bar W=(k_1,\ldots,k_r).
\]
Let $\rev W=x_r\cdots x_1$, and let $\sigma W$ exchange
$a_k$ and $b_k$ at every position.
For the empty word, set
\[
 |1|=\wt(1)=0,\qquad \bar 1=\emptyset,\qquad
 \rev1=\sigma1=1.
\]

\begin{definition}
\label{def:source}
{The letters $a_k$ and $b_k$ correspond to the forms
$f_\tau^{(k)}(t)\,dt$ and $f_\tau^{(k)}(t-w)\,dt$, respectively.
Since the latter may have a pole at $w$, we split the path there.}
For $0<w<z<1$ and a word $W=x_1\cdots x_r$, put
\begin{equation}
\begin{aligned}
 L_w(W;z):=\sum_{j=0}^{r}
 &I_{0,w}[{f_\tau^{(k_1)}}(t-\eta_1w)\,dt
          |\cdots|{f_\tau^{(k_j)}}(t-\eta_jw)\,dt]\\
 {}\times&
 I_{w,z}[{f_\tau^{(k_{j+1})}}(t-\eta_{j+1}w)\,dt
          |\cdots|{f_\tau^{(k_r)}}(t-\eta_rw)\,dt].
\end{aligned}
\label{eq:source}
\end{equation}
\end{definition}
{
The function $L_w(W;z)$ is an elliptic multiple polylogarithm
(cf.~\cite[(4.13)]{BDDT18}), with the integral regularized separately
on either side of $w$.
}

The following coefficients occur in the formula for the regularized
value of $L_w(W;z)$ as $w\to0$.
Set $p(1)=q(1)=1$. For a nonempty word $W=x_1\cdots x_r$,
set $p(W)=q(W)=0$ if some $k_i\ne1$. Otherwise, put
\begin{equation}
\begin{aligned}
 p(W)&:=I^{(0)}_{0,1}\left[
 \frac{dt}{t-\eta_1}\,\middle|\,
 \cdots\,\middle|\,\frac{dt}{t-\eta_r}
 \right],\\
 q(W)&:=I^{(0)}_{0,1}\left[
 \frac{dt}{t}-\eta_r\frac{dt}{t-1}\,\middle|\,
 \cdots\,\middle|\,
 \frac{dt}{t}-\eta_1\frac{dt}{t-1}
 \right].
\end{aligned}
\label{eq:pq}
\end{equation}

The values $p(W),q(W)$ are independent of $\tau$ and vanish
when $|W|=1$. In length two, the identity
\[
 \int_0^1\frac{\log(1-t)}{t}\,dt=-\zeta(2)
\]
gives
\begin{equation}
 p(a_1b_1)=q(a_1b_1)=\zeta(2),\qquad
 p(b_1a_1)=q(b_1a_1)=-\zeta(2),
 \label{eq:pq-low}
\end{equation}
with all other length-two values zero.

\subsection{The differential formula}
{
We express $dL_w(W;z)$ in terms of integrals associated with words
of length $|W|-1$. The maps $P_m$ below collect the terms
multiplying $f_\tau^{(m)}(w)\,dw$ that arise from the lower endpoint
and from adjacent letters.
}
Let $\mathbb K$ be the $\mathbb Q$-subalgebra of $\mathbb C$
generated by all values $p(W)$ and $q(W)$. Set
\[
 \mathcal E=\mathbb K\langle a_k,b_k:k\geq0\rangle,\qquad
 \mathcal I=\bigoplus_{s\geq0}\mathbb K[\mathbb Z_{\geq0}^{\,s}],
\]
where $\mathbb K[S]$ denotes the free $\mathbb K$-module on $S$
and $\mathbb Z_{\geq0}^{\,0}=\{\emptyset\}$.
All maps on words are extended $\mathbb K$-linearly.

For $k,\ell,m\geq0$, define the following linear combination of
letters:
\begin{equation}
 C_m(k,\ell)=
 \begin{cases}
 \begin{aligned}
 &\displaystyle
 \binom{k+\ell-m-1}{\ell-1}b_{k+\ell-m}\\
 &\displaystyle\quad+
 (-1)^m\binom{k+\ell-m-1}{k-1}a_{k+\ell-m}
 \end{aligned},
 &m<k+\ell,\\[1mm]
 a_0,&m=k+\ell=0,\\
 (-1)^{\ell-1}a_0,
 &m=k+\ell,\quad k,\ell\geq1,\\
 0,&\text{otherwise}.
 \end{cases}
 \label{eq:C}
\end{equation}
Here $\binom Nr=0$ for $N\geq0$ and
$r\notin\{0,\ldots,N\}$.

For each $m\geq0$, define a $\mathbb K$-linear map
\[
 P_m:\mathcal E\longrightarrow\mathcal E
\]
by $P_m(1)=0$ and, for $W=x_1\cdots x_r$ with $r\geq1$, by
\begin{equation}
\begin{aligned}
 P_m(W)
 &=
 \sum_{\substack{1\leq i<r\\
       x_i=a_{k_i},\;x_{i+1}=b_{k_{i+1}}}}
 x_1\cdots x_{i-1}\,C_m(k_i,k_{i+1})\,x_{i+2}\cdots x_r\\
 &\quad-
 \sum_{\substack{1\leq i<r\\
       x_i=b_{k_i},\;x_{i+1}=a_{k_{i+1}}}}
 x_1\cdots x_{i-1}\,C_m(k_{i+1},k_i)\,x_{i+2}\cdots x_r\\
 &\quad+
 \begin{cases}
  (-1)^m x_2\cdots x_r, & x_1=b_m,\\
  0, & x_1\neq b_m.
 \end{cases}
\end{aligned}
\label{eq:P}
\end{equation}

\begin{proposition}
\label{prop:differential}
For $0<w<z<1$ and $W=x_1\cdots x_r$ with $r\geq1$, we have
\begin{equation}
\begin{aligned}
 dL_w(W;z)
 &=
 \sum_{m\geq0}
 {f_\tau^{(m)}}(w)\,L_w(P_m(W);z)\,dw\\
 &\quad+
 {f_\tau^{(k_r)}}(z-\eta_r w)\,
 L_w(x_1\cdots x_{r-1};z)\,d(z-\eta_r w).
\end{aligned}
\label{eq:source-differential}
\end{equation}
For the empty word, $dL_w(1;z)=0$.
\end{proposition}

\begin{proof}
By the differential formula for elliptic multiple
polylogarithms (cf.~\cite[\S2.2.2]{BMMS}),
it suffices to express the products of adjacent kernels
in terms of the maps $P_m$.
By comparing the coefficients of $\alpha^{k-1}\beta^{\ell-1}$
in the Fay identity \eqref{eq:fay} with $(z_1,z_2)=(t,t-w)$,
we obtain
\begin{equation}
 {f_\tau^{(k)}}(t){f_\tau^{(\ell)}}(t-w)
 =\sum_{m\geq0}{f_\tau^{(m)}}(w)\,
 C_m(k,\ell)\big|_{a_n={f_\tau^{(n)}}(t),\,b_n={f_\tau^{(n)}}(t-w)}.
 \label{eq:coefficient-fay}
\end{equation}
This gives the first two sums in \eqref{eq:P}.
The boundary term at $0$ gives the last term in \eqref{eq:P}
by ${f_\tau^{(m)}}(-w)=(-1)^m {f_\tau^{(m)}}(w)$,
and the boundary term at $z$ gives the second term in
\eqref{eq:source-differential}.
\end{proof}
\subsection{Comparison of the two paths}
\begin{figure}[htbp]
\centering
\begin{tikzpicture}[x=1cm,y=1cm]
 \coordinate (D) at (1.2,0);
 \coordinate (V) at (3.2,0);
 \coordinate (P) at (3.2,2);

 \draw[->] (0,0) -- (4.5,0) node[right] {$z'$};
 \draw[->] (0,0) -- (0,2.6) node[above] {$w'$};

 \draw[thick,->] (D) -- (2.3,1.1);
 \draw[thick] (2.3,1.1) -- (P);
 \draw[thick,->] (V) -- (3.2,1.1);
 \draw[thick] (3.2,1.1) -- (P);

 \node[above left] at (2.2,1) {$\gamma_{\mathrm d}$};
 \node[right] at (3.2,1) {$\gamma_{\mathrm v}$};
 \fill (D) circle (1.4pt) node[below] {$(\delta,0)$};
 \fill (V) circle (1.4pt) node[below] {$(z,0)$};
 \fill (P) circle (1.4pt) node[above] {$(z,w)$};
\end{tikzpicture}
\caption{The paths $\gamma_{\mathrm v}$ and $\gamma_{\mathrm d}$ ending at $(z,w)$.}
\label{fig:paths}
\end{figure}
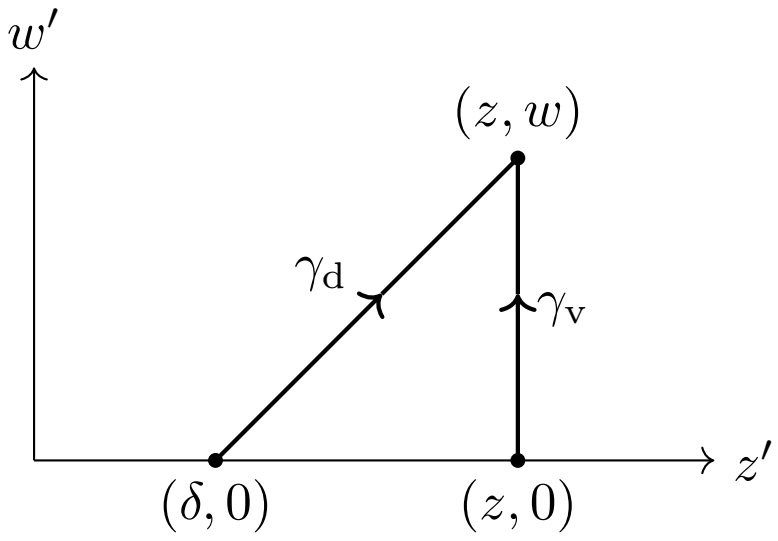

In this subsection, we obtain two expressions for $L_w(W;z)$ by integrating the differential formula
\eqref{eq:source-differential} along two different paths.
Fix $0<w<z<1$ and put $\delta=z-w$.
We consider the following two paths (see Figure~\ref{fig:paths}):
\begin{equation}
 \gamma_{\mathrm v}(t)=(z,t),\qquad
 \gamma_{\mathrm d}(t)=(\delta+t,t),
 \qquad 0\leq t\leq w.
 \label{eq:paths}
\end{equation}

Along $\gamma_{\mathrm v}$, the first coordinate is constant,
while along $\gamma_{\mathrm d}$, the difference between
the two coordinates is constant.
Thus the differential formula \eqref{eq:source-differential}
takes different forms along the two paths.
Since both paths end at $(z,w)$, we have
\[
\begin{aligned}
 L_w(W;z)
 &=\Reg^{(\kappa)}_{\epsilon\to0}\left(
   L_\epsilon(W;z)
   +\int_\epsilon^w \frac{d}{dt}L_t(W;z)\,dt\right)\\
 &=\Reg^{(\kappa)}_{\epsilon\to0}\left(
   L_\epsilon(W;\delta+\epsilon)
   +\int_\epsilon^w \frac{d}{dt}L_t(W;\delta+t)\,dt\right).
\end{aligned}
\]
By applying the differential formula repeatedly to the
integrands, we obtain two expressions for $L_w(W;z)$.
In \S\ref{sec:corner}, we derive relations among
elliptic multiple zeta values by comparing the
regularized values of these two expressions at $(z,w)=(1,1)$,
first letting $w\to z$ and then $z\to1$.

We first compute the regularized value of $L_w(W;z)$
as $w\to0$ with $z$ fixed.
\begin{proposition}
\label{prop:collision}
Let $W=x_1\cdots x_r$ be a word and fix $0<a<1$. Then
\begin{equation}
\begin{aligned}
 &\Reg^{(\kappa)}_{\epsilon\to0}
 I_{\epsilon,a}\left[
 {f_\tau^{(k_1)}}(t-\eta_1\epsilon)\,dt
 \,\middle|\,\cdots\,\middle|\,
 {f_\tau^{(k_r)}}(t-\eta_r\epsilon)\,dt
 \right]\\
 &=\sum_{j=0}^{r}q(x_1\cdots x_j)
 I_{0,a}\left[
 {f_\tau^{(k_{j+1})}}(t)\,dt\,\middle|\,\cdots\,\middle|\,
 {f_\tau^{(k_r)}}(t)\,dt
 \right],
\end{aligned}
\label{eq:collision-tail}
\end{equation}
\begin{equation}
\begin{aligned}
 \Reg^{(\kappa)}_{\epsilon\to0}L_\epsilon(W;a)
 &=\sum_{0\le i\le j\le r}
 p(x_1\cdots x_i)q(x_{i+1}\cdots x_j)\\
 &\qquad{}\times I_{0,a}\left[
 {f_\tau^{(k_{j+1})}}(t)\,dt\,\middle|\,\cdots\,\middle|\,
 {f_\tau^{(k_r)}}(t)\,dt
 \right].
\end{aligned}
\label{eq:collision-source}
\end{equation}
\end{proposition}

\begin{proof}
We calculate the two integrals by using their generating series.
In the algebra $\prod_W\mathbb C W$ with concatenation product, put
\[
\begin{aligned}
 \mathscr F_{u,v}^{h}
 &:=\sum_W I_{u,v}\!\left[
 {f_\tau^{(k_1)}}(t-\eta_1h)\,dt\mid\cdots\mid
 {f_\tau^{(k_r)}}(t-\eta_rh)\,dt\right]W,\\
 \Phi&:=\sum_W p(W)W,\qquad
 \Psi:=\sum_W q(W)W.
\end{aligned}
\]
All asymptotic formulas below are coefficientwise; the exponent $M$
in an error term may depend on the word under consideration.

For two one-forms $\alpha_0,\alpha_1$ with at most simple poles
at $0,1$ and no poles in $(0,1)$, put
\[
 \mathscr J_{u,v}(\alpha_0,\alpha_1):=
 \sum_{r\geq0}\sum_{\eta_1,\ldots,\eta_r\in\{0,1\}}
 I^{(0)}_{u,v}[\alpha_{\eta_1}|\cdots|\alpha_{\eta_r}]
 x_{\eta_1}\cdots x_{\eta_r},
 \qquad (x_0,x_1)=(a_1,b_1).
\]
If $R_i$ is the residue of $\alpha_0 a_1+\alpha_1 b_1$ at $i$,
then
\[
\begin{aligned}
 \mathscr J_{0,\xi}(\alpha_0,\alpha_1)
 &=e^{(\log\xi)R_0}+O(\xi(1+|\log\xi|)^M),\\
 \mathscr J_{1-\xi,1}(\alpha_0,\alpha_1)
 &=e^{-(\log\xi)R_1}+O(\xi(1+|\log\xi|)^M).
\end{aligned}
\]
Indeed, we have
\[
 \int_{\delta<s_1<\cdots<s_n<\xi}
 \frac{ds_1\cdots ds_n}{s_1\cdots s_n}
 =\frac{(\log\xi-\log\delta)^n}{n!}.
\]
After decomposing each form into its polar and regular parts
at the endpoint, the terms containing at least one regular
part are estimated by the substitution $s=\xi u$ (at $0$),
which gives a factor $\xi$. The remaining regularized integrals
are bounded by polynomials in $|\log\xi|$.
The same argument applies at $1$.

By the path composition formula,
\[
\begin{aligned}
 \mathscr J_{\xi_0,1-\xi_1}(\alpha_0,\alpha_1)
 &=
 \mathscr J_{0,\xi_0}(\alpha_0,\alpha_1)^{-1}
 \mathscr J_{0,1}(\alpha_0,\alpha_1)\times
 \mathscr J_{1-\xi_1,1}(\alpha_0,\alpha_1)^{-1}.
\end{aligned}
\]
In particular, its polynomial part in the endpoint logarithms is
\[
 e^{-(\log\xi_0)R_0}
 \mathscr J_{0,1}(\alpha_0,\alpha_1)
 e^{(\log\xi_1)R_1}.
\]

First, we compute $\mathscr F_{0,\epsilon}^{\epsilon}$.
By the substitution $t=\epsilon u$, we have
\[
 {f_\tau^{(k)}}(t-\eta\epsilon)\,dt
 =
 \delta_{k,1}\frac{du}{u-\eta}+O(\epsilon)\,du.
\]
For the two forms $du/u$ and $du/(u-1)$, we have
\[
 \mathscr J_{0,1}\left(\frac{du}{u},\frac{du}{u-1}\right)=\Phi,
 \qquad (R_0,R_1)=(a_1,b_1).
\]
Since $\log(s_i/\epsilon)=\ell_{s_i}-\ell_\epsilon$,
taking regularized values at the two endpoints gives
\begin{equation}
 \mathscr F_{0,\epsilon}^{\epsilon}
 =e^{\ell_\epsilon a_1}\Phi e^{-\ell_\epsilon b_1}
 +O(\epsilon(1+|\log\epsilon|)^M).
 \label{eq:collision-short-series}
\end{equation}
The error follows from the factor $\epsilon$ in every term
containing a regular form after scaling.

Next, we compute $\mathscr F_{\epsilon,h_\epsilon}^{\epsilon}$, where
\[
 h_\epsilon:=\sqrt{\epsilon},\qquad
 R_\epsilon:=\frac{1}{\sqrt{\epsilon}}.
\]
The substitution $v=\epsilon/t$ changes the interval
$[\epsilon+s,h_\epsilon]$ to $[1-\xi,1/R_\epsilon]$, where
$\xi=s/(\epsilon+s)$. We have
\[
 \frac{dt}{t-\eta\epsilon}
 =-\left(\frac{dv}{v}-\eta\frac{dv}{v-1}\right).
\]
For the two forms $dv/v$ and $dv/v-dv/(v-1)$, we have
\[
 \mathscr J_{0,1}\left(
 \frac{dv}{v},\frac{dv}{v}-\frac{dv}{v-1}
 \right)=\rev\Psi,
 \qquad (R_0,R_1)=(a_1+b_1,-b_1).
\]
Applying the above formula with
$\xi_0=1/R_\epsilon$ and $\xi_1=\xi$ and reversing the order
of integration, we obtain the polynomial part in
$\log R_\epsilon$ and $\log\xi$:
\[
 e^{-(\log\xi)b_1}\Psi e^{(\log R_\epsilon)(a_1+b_1)}.
\]
Since
\[
 \log\xi=\ell_s-\ell_\epsilon-\log(1+s/\epsilon),
\]
regularization at $s=0$ replaces $\log\xi$ by $-\ell_\epsilon$.
The error at $v=1/R_\epsilon$ is
$O(R_\epsilon^{-1}(1+|\log\epsilon|)^M)$
after taking this constant term.
To estimate the terms containing a regular form, split the interval
at $2\epsilon$. On $[\epsilon,2\epsilon]$, the substitution
$t=\epsilon u$ gives a factor $\epsilon$. On $[2\epsilon,h_\epsilon]$,
the absolute integrals of the regular and polar forms are
$O(h_\epsilon)$ and $O(1+|\log R_\epsilon|)$, respectively. Thus
\[
 \mathscr F_{\epsilon,h_\epsilon}^{\epsilon}
 =e^{\ell_\epsilon b_1}\Psi e^{(\log R_\epsilon)(a_1+b_1)}
 +O(\sqrt{\epsilon}(1+|\log\epsilon|)^M).
\]

Finally, we compare $\mathscr F_{h_\epsilon,a}^{\epsilon}$ with
$\mathscr F_{h_\epsilon,a}^{0}$. Since the regular parts of ${f_\tau^{(k)}}$ are
holomorphic near $[0,a]$, we have
\[
 \int_{h_\epsilon}^a|{f_\tau^{(k)}}(t-\epsilon)-{f_\tau^{(k)}}(t)|\,dt
 \leq \int_{h_\epsilon}^a\frac{\epsilon\,dt}{t(t-\epsilon)}
       +O(\epsilon)
 =O(\sqrt{\epsilon}).
\]
Expanding a difference of iterated integrals one factor at
a time, with all other absolute integrals bounded by
$O(1+|\log\epsilon|)$, gives
\[
 \mathscr F_{h_\epsilon,a}^{\epsilon}
 =\mathscr F_{h_\epsilon,a}^{0}
 +O(\sqrt{\epsilon}(1+|\log\epsilon|)^M).
\]
The residue at $0$ for $h=0$ is $a_1+b_1$. By the path
composition formula and the same endpoint estimate as above,
now with $\Reg^{(\kappa)}$, we have
\[
 \mathscr F_{h_\epsilon,a}^{0}
 =e^{-\ell_{h_\epsilon}(a_1+b_1)}\mathscr F_{0,a}^{0}
 +O(\sqrt{\epsilon}(1+|\log\epsilon|)^M).
\]
Since $\log R_\epsilon-\ell_{h_\epsilon}=-\ell_\epsilon$,
we obtain
\begin{equation}
 \mathscr F_{\epsilon,a}^{\epsilon}
 =e^{\ell_\epsilon b_1}\Psi e^{-\ell_\epsilon(a_1+b_1)}
   \mathscr F_{0,a}^{0}
 +O(\sqrt{\epsilon}(1+|\log\epsilon|)^M).
 \label{eq:collision-tail-series}
\end{equation}

Taking constant terms, first in this formula and then in its
product with \eqref{eq:collision-short-series}, gives
\[
\begin{aligned}
 \Reg^{(\kappa)}_{\epsilon\to0}
 \mathscr F_{\epsilon,a}^{\epsilon}
 &=\Psi\mathscr F_{0,a}^{0},\\
 \Reg^{(\kappa)}_{\epsilon\to0}
 \sum_W L_\epsilon(W;a)W
 &=\Phi\Psi\mathscr F_{0,a}^{0}.
\end{aligned}
\]
The coefficients of $W$ give \eqref{eq:collision-tail}
and \eqref{eq:collision-source}, respectively.
\end{proof}
By using Proposition~\ref{prop:collision} and the differential
formula, we express $L_w(W;z)$ along each of the two paths.
Define $\mathbb K$-linear maps
\[
 \ev_{\mathrm v}^{z,w},\ev_{\mathrm d}^{z,w}:
 \mathcal E\otimes_{\mathbb K}\mathcal I\longrightarrow\mathbb C
\]
by the following formulas for a word $U=x_1\cdots x_r$
and $(j_1,\ldots,j_s)\in\mathbb Z_{\geq0}^{\,s}$, $s\geq0$:
\begin{equation}
\begin{aligned}
 \ev_{\mathrm v}^{z,w}\bigl(U\otimes(j_1,\ldots,j_s)\bigr)
 &:=
 I_{0,w}\!\left[
 {f_\tau^{(k_1)}}(t-\eta_1z)\,dt\mid\cdots\mid
 {f_\tau^{(k_r)}}(t-\eta_rz)\,dt\right]\\
 &\qquad{}\times
 I_{0,z}\!\left[{f_\tau^{(j_1)}}(t)\,dt\mid\cdots\mid {f_\tau^{(j_s)}}(t)\,dt\right],\\
 \ev_{\mathrm d}^{z,w}\bigl(U\otimes(j_1,\ldots,j_s)\bigr)
 &:=
 I_{0,w}\!\left[
 {f_\tau^{(k_1)}}(t+\eta_1\delta)\,dt\mid\cdots\mid
 {f_\tau^{(k_r)}}(t+\eta_r\delta)\,dt\right]\\
 &\qquad{}\times
 I_{0,\delta}\!\left[{f_\tau^{(j_1)}}(t)\,dt\mid\cdots\mid {f_\tau^{(j_s)}}(t)\,dt\right].
\end{aligned}
\label{eq:ev-paths}
\end{equation}

For a word $U$, a letter $u$, and $K\in\mathcal I$, we write
\[
 (U\otimes K)\cdot u:=Uu\otimes K.
\]
For fixed $u$, we extend this operation $\mathbb K$-linearly
to $\mathcal E\otimes_{\mathbb K}\mathcal I$.
Define the $\mathbb K$-linear maps
\[
 T_{\mathrm v},T_{\mathrm d}:
 \mathcal E\longrightarrow\mathcal E\otimes_{\mathbb K}\mathcal I
\]
recursively by $T_{\mathrm v}(1)=T_{\mathrm d}(1)=1\otimes\emptyset$
and, for each word $W=x_1\cdots x_r$ of length $r\geq1$, by
\begin{equation}
\label{eq:T}
\begin{aligned}
 T_{\mathrm v}(W)
 &=\sum_{W=W_1W_2W_3}p(W_1)q(W_2)\,(1\otimes\bar{W_3})
   +\sum_{m\geq0}T_{\mathrm v}(P_m(W))\cdot a_m\\
 &\quad+(-1)^{k_r+1}\eta_r\,
   T_{\mathrm v}(x_1\cdots x_{r-1})\cdot b_{k_r},\\[3pt]
 T_{\mathrm d}(W)
 &=\sum_{W=W_1W_2W_3}p(W_1)q(W_2)\,(1\otimes\bar{W_3})
   +\sum_{m\geq0}T_{\mathrm d}(P_m(W))\cdot a_m\\
 &\quad+(1-\eta_r)\,
   T_{\mathrm d}(x_1\cdots x_{r-1})\cdot b_{k_r}.
\end{aligned}
\end{equation}
Here $\sum_{W=W_1W_2W_3}$ runs over all triples of possibly empty words
$(W_1,W_2,W_3)$ whose concatenation is $W$.

\begin{theorem}
\label{thm:functional}
For every word $W$ and $0<w<z<1$, we have
\begin{equation}
 \ev_{\mathrm v}^{z,w}(T_{\mathrm v}(W))
 =L_w(W;z)
 =\ev_{\mathrm d}^{z,w}(T_{\mathrm d}(W)).
 \label{eq:functional}
\end{equation}
\end{theorem}

\begin{proof}
We prove the assertion by induction on $r=|W|$.
The case $r=0$ is immediate. Let $W=x_1\cdots x_r$ ($r\geq1$).

By \eqref{eq:ev-paths}, \eqref{eq:T}, and the induction hypothesis,
we have
\[
\begin{aligned}
 \frac{d}{dt}\ev_{\mathrm v}^{z,t}(T_{\mathrm v}(W))
 &=
 \sum_{m\geq0}{f_\tau^{(m)}}(t)L_t(P_m(W);z)\\
 &\quad
 +(-1)^{k_r+1}\eta_r {f_\tau^{(k_r)}}(t-z)
 L_t(x_1\cdots x_{r-1};z)\\
 &=
 \sum_{m\geq0}{f_\tau^{(m)}}(t)L_t(P_m(W);z)
 -\eta_r {f_\tau^{(k_r)}}(z-t)L_t(x_1\cdots x_{r-1};z)\\
 &=\frac{d}{dt}L_t(W;z),
\end{aligned}
\]
and
\[
\begin{aligned}
 \frac{d}{dt}\ev_{\mathrm d}^{\delta+t,t}(T_{\mathrm d}(W))
 &=
 \sum_{m\geq0}{f_\tau^{(m)}}(t)L_t(P_m(W);\delta+t)\\
 &\quad
 +(1-\eta_r){f_\tau^{(k_r)}}(\delta+t)
 L_t(x_1\cdots x_{r-1};\delta+t)\\
 &=\frac{d}{dt}L_t(W;\delta+t).
\end{aligned}
\]
Here we used ${f_\tau^{(k)}}(-z)=(-1)^k {f_\tau^{(k)}}(z)$ and
Proposition~\ref{prop:differential}.

Next, we compare the regularized values at $t=0$.
For a nonempty word $U=x_1\cdots x_s$, we have
\[
\begin{aligned}
 &I_{0,t}\left[
 {f_\tau^{(k_1)}}(u-\eta_1z)\,du\mid\cdots\mid
 {f_\tau^{(k_s)}}(u-\eta_sz)\,du
 \right]\\
 &=
 \begin{cases}
  \displaystyle\frac{\ell_t^s}{s!}
   +O(t(1+|\log t|)^M),&U=a_1^s,\\[2mm]
  O(t(1+|\log t|)^M),&U\neq a_1^s.
 \end{cases}
\end{aligned}
\]
Indeed, for $0<u<t$ and sufficiently small $t$, we have
\[
 {f_\tau^{(k)}}(u-\eta z)
 =
 \begin{cases}
  u^{-1}+O(1),&(k,\eta)=(1,0),\\
  O(1),&\text{otherwise}.
 \end{cases}
\]
The same estimates hold for the diagonal path, with
${f_\tau^{(k)}}(u+\eta\delta)$ in place of ${f_\tau^{(k)}}(u-\eta z)$.
Thus, for every word $U$ and index word $\bm{j}$, we have
\[
\begin{aligned}
 \Reg^{(\kappa)}_{t\to0}
 \ev_{\mathrm v}^{z,t}(U\otimes\bm{j})
 &=
 \delta_{|U|,0}
 \ev_{\mathrm v}^{z,w}(1\otimes\bm{j}),\\
 \Reg^{(\kappa)}_{t\to0}
 \ev_{\mathrm d}^{\delta+t,t}(U\otimes\bm{j})
 &=
 \delta_{|U|,0}
 \ev_{\mathrm d}^{z,w}(1\otimes\bm{j}).
\end{aligned}
\]
By \eqref{eq:T} and Proposition~\ref{prop:collision}, we obtain
\[
\begin{aligned}
 &\Reg^{(\kappa)}_{t\to0}
 \ev_{\mathrm v}^{z,t}(T_{\mathrm v}(W))\\
 &=
 \sum_{W=W_1W_2W_3}p(W_1)q(W_2)\,
 \ev_{\mathrm v}^{z,w}(1\otimes\bar{W_3})\\
 &=
 \Reg^{(\kappa)}_{t\to0}L_t(W;z),
\end{aligned}
\]
and similarly,
\[
\begin{aligned}
 &\Reg^{(\kappa)}_{t\to0}
 \ev_{\mathrm d}^{\delta+t,t}(T_{\mathrm d}(W))\\
 &=
 \sum_{W=W_1W_2W_3}p(W_1)q(W_2)\,
 \ev_{\mathrm d}^{z,w}(1\otimes\bar{W_3})\\
 &=
 \Reg^{(\kappa)}_{t\to0}L_t(W;\delta).
\end{aligned}
\]

It remains to show that
\[
 \Reg^{(\kappa)}_{t\to0}L_t(W;\delta)
 =
 \Reg^{(\kappa)}_{t\to0}L_t(W;\delta+t).
\]
By the path composition formula at $\delta$, we have
\[
\begin{aligned}
 &L_t(W;\delta+t)-L_t(W;\delta)\\
 &\quad=
 \sum_{i=0}^{r-1}
 L_t(x_1\cdots x_i;\delta)
 I_{\delta,\delta+t}\left[
 {f_\tau^{(k_{i+1})}}(u-\eta_{i+1}t)\,du\mid\cdots\mid
 {f_\tau^{(k_r)}}(u-\eta_rt)\,du
 \right].
\end{aligned}
\]
Since $\delta$ is fixed with $0<\delta<1$, for sufficiently
small $t$ we have
\[
 \sup_{\delta\leq u\leq\delta+t}
 |{f_\tau^{(k_j)}}(u-\eta_jt)|=O(1).
\]
Hence,
\[
 I_{\delta,\delta+t}\left[
 {f_\tau^{(k_{i+1})}}(u-\eta_{i+1}t)\,du\mid\cdots\mid
 {f_\tau^{(k_r)}}(u-\eta_rt)\,du
 \right]
 =O(t^{r-i}).
\]
On the other hand, by the asymptotic formulas in the proof
of Proposition~\ref{prop:collision}, we have
\[
 L_t(x_1\cdots x_i;\delta)
 =O((1+|\log t|)^M).
\]
Combining these estimates, we obtain
\[
 L_t(W;\delta+t)-L_t(W;\delta)
 =O(t(1+|\log t|)^M),
\]
and therefore
\[
 \Reg^{(\kappa)}_{t\to0}L_t(W;\delta)
 =
 \Reg^{(\kappa)}_{t\to0}L_t(W;\delta+t).
\]
Consequently, along each path the difference is constant in $t$
and has regularized value zero at $t=0$. Taking $t=w$ and using
$\delta+w=z$ gives \eqref{eq:functional}.
\end{proof}
\subsection{Specialization to elliptic multiple zeta values}
\label{sec:corner}
We derive relations among elliptic multiple zeta
values from Theorem~\ref{thm:functional} by taking regularized
values first at $w=z$ and then at $z=1$.

\begin{definition}
\label{def:corner}
For a function $F(z,w)$ on $0<w<z<1$, define
\begin{equation}
 \operatorname{sp}_{1,1}F
 :=\Reg^{(\kappa)}_{z\to1}\bigl(\Reg^{(\kappa)}_{w\to z}F(z,w)\bigr),
 \label{eq:sp}
\end{equation}
provided the two expansions required in
Definition~\ref{def:reg} exist, first in $z-w$ for fixed $z$
and then in $1-z$.
\end{definition}
Define $\mathbb K$-linear maps
\[
 S_{\mathrm v},S_{\mathrm d}:
 \mathcal E\otimes_{\mathbb K}\mathcal I\longrightarrow\mathcal I
\]
by the following formulas for a word $U$ and an index word
$\bm{j}=(j_1,\ldots,j_s)$:
\begin{align}
 S_{\mathrm v}(U\otimes\bm{j})
 &:=
 \sum_{U=U_1U_2U_3}
 q(\sigma U_1)(-1)^{|U_3|}q(\rev U_3)\,
 \bigl(\bar{U_2}\shuffle\bm{j}\bigr),
 \label{eq:Sv}\\
 S_{\mathrm d}(U\otimes\bm{j})
 &:=
 \delta_{s,0}\sum_{U=U_1U_2}q(\sigma U_1)\,\bar{U_2}.
 \label{eq:Sd}
\end{align}
Here $\shuffle$ denotes the usual shuffle product on $\mathcal I$.

{
For fixed $\tau$, we extend $\bm{j}\mapsto I^A(\bm{j};\tau)$
by $\mathbb K$-linearity to a map $I^A(\,\cdot\,;\tau):\mathcal I\to\mathbb C$.
}
{The following proposition identifies the specializations of the
two path integrals with the evaluations of $S_{\mathrm v}$ and
$S_{\mathrm d}$, respectively.}
\begin{proposition}
\label{prop:specialization}
For every $H\in\mathcal E\otimes_{\mathbb K}\mathcal I$ and
$\gamma\in\{\mathrm v,\mathrm d\}$, the function
$(z,w)\mapsto\ev_\gamma^{z,w}(H)$ satisfies the assumptions of
Definition~\ref{def:corner}, and
\begin{equation}
 \operatorname{sp}_{1,1}
 \bigl((z,w)\mapsto\ev_\gamma^{z,w}(H)\bigr)
 =
 I^A\bigl(S_\gamma(H){;\tau}\bigr).
 \label{eq:compatibility}
\end{equation}
\end{proposition}

\begin{proof}
It suffices to consider $H=U\otimes\bm{j}$, where
$U=x_1\cdots x_r$ and $\bm{j}=(j_1,\ldots,j_s)$.

First, we consider the diagonal path. Put $\delta=z-w$.
By the substitution $u=t+\delta$, we have
\[
\begin{aligned}
 &I_{0,w}\!\left[
 {f_\tau^{(k_1)}}(t+\eta_1\delta)\,dt\mid\cdots\mid
 {f_\tau^{(k_r)}}(t+\eta_r\delta)\,dt
 \right]\\
 &=
 I_{\delta,z}\!\left[
 {f_\tau^{(k_1)}}(u-(1-\eta_1)\delta)\,du\mid\cdots\mid
 {f_\tau^{(k_r)}}(u-(1-\eta_r)\delta)\,du
 \right].
\end{aligned}
\]
By \eqref{eq:collision-tail} applied to $\sigma U$ and
\[
 \Reg^{(\kappa)}_{\delta\to0}
 I_{0,\delta}\!\left[
 {f_\tau^{(j_1)}}(t)\,dt\mid\cdots\mid {f_\tau^{(j_s)}}(t)\,dt
 \right]
 =\delta_{s,0},
\]
where the latter follows as in the proof of
Theorem~\ref{thm:functional}, we obtain
\begin{equation}
 \operatorname{sp}_{1,1}
 \bigl((z,w)\mapsto\ev_{\mathrm d}^{z,w}(H)\bigr)
 =
 \delta_{s,0}\sum_{U=U_1U_2}q(\sigma U_1)I^A(\bar{U_2}{;\tau})
 =
 I^A(S_{\mathrm d}(H){;\tau}).
 \label{eq:diagonal-value}
\end{equation}

Next, we consider the vertical path. We have
\[
\begin{aligned}
 &\Reg^{(\kappa)}_{w\to z}
 I_{0,w}\!\left[
 {f_\tau^{(k_1)}}(t-\eta_1z)\,dt\mid\cdots\mid
 {f_\tau^{(k_r)}}(t-\eta_rz)\,dt
 \right]\\
 &=
 I_{0,z}\!\left[
 {f_\tau^{(k_1)}}(t-\eta_1z)\,dt\mid\cdots\mid
 {f_\tau^{(k_r)}}(t-\eta_rz)\,dt
 \right].
\end{aligned}
\]
Fix $0<c<1$ and split the interval $[0,z]$ at $c$.
On $[0,c]$, by the substitution $u=t+1-z$ and periodicity,
we have
\[
 {f_\tau^{(k_i)}}(t-\eta_i z)
 =
 {f_\tau^{(k_i)}}\bigl(u-(1-\eta_i)(1-z)\bigr).
\]
Applying \eqref{eq:collision-tail} to $\sigma U$
(as in the proof of Theorem~\ref{thm:functional},
the upper endpoint $c+1-z$ may be replaced by $c$),
we obtain
\begin{equation}
\label{eq:lower-specialization}
\begin{aligned}
 &\Reg^{(\kappa)}_{z\to1} I_{0,c}\!\left[
 {f_\tau^{(k_1)}}(t-\eta_1z)\,dt\mid\cdots\mid
 {f_\tau^{(k_r)}}(t-\eta_rz)\,dt
 \right]\\
 &=
 \sum_{i=0}^r q\bigl(\sigma(x_1\cdots x_i)\bigr)
 I_{0,c}\!\left[
 {f_\tau^{(k_{i+1})}}(t)\,dt\mid\cdots\mid {f_\tau^{(k_r)}}(t)\,dt
 \right].
\end{aligned}
\end{equation}

Similarly, on $[c,z]$, the substitution $u=1-t$ gives
\[
 {f_\tau^{(k_i)}}(t-\eta_i z)
 =
 (-1)^{k_i}{f_\tau^{(k_i)}}\bigl(u-\eta_i(1-z)\bigr).
\]
Applying \eqref{eq:collision-tail} to $\rev U$,
we obtain
\begin{equation}
\label{eq:upper-specialization}
\begin{aligned}
 &\Reg^{(\kappa)}_{z\to1} I_{c,z}\!\left[
 {f_\tau^{(k_1)}}(t-\eta_1z)\,dt\mid\cdots\mid
 {f_\tau^{(k_r)}}(t-\eta_rz)\,dt
 \right]\\
 &=
 \sum_{i=0}^r
 I_{c,1}\!\left[
 {f_\tau^{(k_1)}}(t)\,dt\mid\cdots\mid {f_\tau^{(k_i)}}(t)\,dt
 \right]
 (-1)^{r-i}q\bigl(\rev(x_{i+1}\cdots x_r)\bigr).
\end{aligned}
\end{equation}
Here we used
$k_{i+1}+\cdots+k_r=r-i$
whenever $q(\rev(x_{i+1}\cdots x_r))\ne0$.

By the path composition formula,
\eqref{eq:lower-specialization}, and
\eqref{eq:upper-specialization}, we have
\[
\begin{aligned}
 &\Reg^{(\kappa)}_{z\to1}I_{0,z}\!\left[
 {f_\tau^{(k_1)}}(t-\eta_1z)\,dt\mid\cdots\mid
 {f_\tau^{(k_r)}}(t-\eta_rz)\,dt
 \right]\\
 &=
 \sum_{U=U_1U_2U_3}q(\sigma U_1)(-1)^{|U_3|}
 q(\rev U_3)I^A(\bar{U_2}{;\tau}).
\end{aligned}
\]
Thus, by the shuffle relation,
\begin{equation}
\label{eq:vertical-value}
\begin{aligned}
 \operatorname{sp}_{1,1}
 \bigl((z,w)\mapsto\ev_{\mathrm v}^{z,w}(H)\bigr)
 &=
 \sum_{U=U_1U_2U_3}q(\sigma U_1)(-1)^{|U_3|}q(\rev U_3)
 I^A(\bar{U_2}{;\tau})I^A(\bm{j}{;\tau})\\
 &=
 I^A(S_{\mathrm v}(H){;\tau}).
\end{aligned}
\end{equation}
The existence of the required asymptotic expansions follows
from Proposition~\ref{prop:collision} and the endpoint
expansions of regularized iterated integrals.
\end{proof}
\begin{theorem}
\label{thm:relation}
The $\mathbb K$-linear map
\begin{equation}
 \mathcal R
 := S_{\mathrm v}\circ T_{\mathrm v}-S_{\mathrm d}\circ T_{\mathrm d}
 :\mathcal E\longrightarrow\mathcal I
 \label{eq:R}
\end{equation}
satisfies $I^A{(\,\cdot\,;\tau)}\circ\mathcal R=0$ for every $\tau$ in the upper half-plane.
\end{theorem}

\begin{proof}
By Theorem~\ref{thm:functional} and
Proposition~\ref{prop:specialization},
\[
 I^A(S_{\mathrm v}T_{\mathrm v}(W){;\tau})
 =\operatorname{sp}_{1,1} L_w(W;z)
 =I^A(S_{\mathrm d}T_{\mathrm d}(W){;\tau}).
\]
\end{proof}
\section{Length-three relations}
\label{sec:dimension}
In this section, we apply Theorem~\ref{thm:relation} to elliptic
multiple zeta values of length three in even weight. We derive
relations modulo values of smaller length and express them in
terms of Laurent polynomials to obtain an upper bound for $D_{2n}^3$.

\subsection{Relations modulo smaller length}
\begin{lemma}
\label{lem:even-short}
For $i,j,k\geq0$ with $w=i+j+k$ even, we have
\[
 I^A(i{;\tau})I^A(j,k{;\tau})\in E_w^{\leq2}.
\]
\end{lemma}

\begin{proof}
If $i$ is odd, then $I^A(i{;\tau})=0$.
If $i$ is even, then $j+k$ is even, so the reflection
and shuffle relations give
\[
 I^A(j,k{;\tau})=I^A(k,j{;\tau})=\frac12 I^A(j{;\tau})I^A(k{;\tau}).
\]
Hence, by the formula $I^A(m{;\tau})=-2\zeta(m)$ for even $m$
(cf.~\cite[Proposition~2.4(1)]{Mat17}) and Euler's formula, we have
\[
 I^A(i{;\tau})I^A(j,k{;\tau})
 =\frac12 I^A(i{;\tau})I^A(j{;\tau})I^A(k{;\tau})
 \in\mathbb Q I^A(w{;\tau})\subset E_w^{\leq2}.
\]
Here we use $\zeta(0)=-1/2$.
\end{proof}

For a word $W$ of length three and weight $w$, denote by
$\rho(W)$ the length-three component of $\mathcal R(W)$.
By \eqref{eq:T}, \eqref{eq:Sv} and \eqref{eq:Sd},
$\rho(W)$ is obtained by retaining only the terms in which
$p$ and $q$ are evaluated on the empty word.
In particular, it is an integer linear combination of
indices of length three and weight $w$.

\begin{proposition}
\label{prop:even-leading}
Let $w$ be even. For every word $W$ of length three and
weight $w$, we have
\[
 I^A(\rho(W){;\tau})\equiv0\pmod{E_w^{\leq2}}.
\]
Moreover, for $i+j+k=w$, we have
\[
 I^A(i,j,k{;\tau})+I^A(j,i,k{;\tau})+I^A(j,k,i{;\tau})
 \equiv0\pmod{E_w^{\leq2}}.
\]
\end{proposition}

\begin{proof}
Recall that $p$ and $q$ vanish on words of length one
and on words containing a letter of index different from $1$.
Since $|W|=3$ and $\wt(W)=w$ is even, it follows from
\eqref{eq:pq-low} that
\[
 \mathcal R(W)-\rho(W)\in
 \begin{cases}
 {\mathbb Q\zeta(2)\cdot(w-2)},&w\geq2,\\
 \{0\},&w=0.
 \end{cases}
\]
 {Here $(w-2)$ denotes the index of length one.}
For $w\geq2$, by $I^A(2{;\tau})=-2\zeta(2)$
(cf.~\cite[Proposition~2.4(1)]{Mat17}) and the shuffle relation, we have
\[
 \zeta(2)I^A(w-2{;\tau})
 =-\frac12\bigl(I^A(2,w-2{;\tau})+I^A(w-2,2{;\tau})\bigr)
 \in E_w^{\leq2}.
\]
Thus, by Theorem~\ref{thm:relation}, we obtain
\[
 I^A(\rho(W){;\tau})
 =-I^A(\mathcal R(W)-\rho(W){;\tau})
 \in E_w^{\leq2}.
\]

For the second assertion, by the shuffle relation and
Lemma~\ref{lem:even-short}, we have
\[
 I^A(i,j,k{;\tau})+I^A(j,i,k{;\tau})+I^A(j,k,i{;\tau})
 =I^A(i{;\tau})I^A(j,k{;\tau})\in E_w^{\leq2}.
\]
\end{proof}
\subsection{\texorpdfstring{{The Fay-shuffle space of length three}}{The Fay-shuffle space of length three}}
\label{subsec:dual-fsh}
{
Matthes~\cite{Mat17} studied the Fay-shuffle space of length two,
whose polynomial part was later studied by Hara, Sakugawa and Tasaka~\cite{HST26}.
For length three, Cao, Li and Zhou~\cite[Theorem~0.3]{CLZ26}
computed the Hilbert series of the Fay-shuffle space in even weight.
}

\begin{definition}
\label{def:FSh3}
For $w\geq0$, let $\mathrm{FSh}_3(w)$ be the
$\mathbb Q$-linear space of Laurent polynomials
\[
 P(X,Y,Z)=
 \sum_{\substack{i,j,k\geq0\\i+j+k=w}}
 c_{i,j,k}X^{i-1}Y^{j-1}Z^{k-1}
 \qquad(c_{i,j,k}\in\mathbb Q)
\]
satisfying
\begin{equation}
\label{eq:FSh-shuffle}
 P(X,Y,Z)+P(Y,X,Z)+P(Y,Z,X)=0
\end{equation}
and
\begin{equation}
\label{eq:FSh-Fay}
\begin{aligned}
 &P(X,Y,Z)+P(X,Y+Z,-Z)\\
 &+P(X+Y+Z,-Y-Z,Y)+P(-X-Y-Z,X,Y)=0.
\end{aligned}
\end{equation}
\end{definition}
{
Subtracting the shuffle equation for $(Z,Y,X)$ from that for
$(X,Y,Z)$ gives
}
\begin{equation}
\label{eq:FSh-reversal}
 P(X,Y,Z)=P(Z,Y,X).
\end{equation}
\begin{proposition}
\label{prop:FSh-duality}
For even $w\geq0$, the map
\[
\begin{aligned}
 (E_w^{\leq3}/E_w^{\leq2})^*
 &\longrightarrow \mathrm{FSh}_3(w),\\
 \lambda&\longmapsto
 \sum_{i+j+k=w}
 \lambda([I^A(i,j,k{;\tau})])
 X^{i-1}Y^{j-1}Z^{k-1}
\end{aligned}
\]
is a well-defined injection, where $[f]$ denotes the class of $f$
modulo $E_w^{\leq2}$. In particular,
\begin{equation}
\label{eq:B-FSh}
 D_w^3\leq\dim_{\mathbb Q}\mathrm{FSh}_3(w).
\end{equation}
\end{proposition}

\begin{proof}
Let $P$ be the Laurent polynomial associated with $\lambda$
by the above map. By Proposition~\ref{prop:even-leading},
we have
\[
\begin{aligned}
 &P(X,Y,Z)+P(Y,X,Z)+P(Y,Z,X)\\
 &\quad=\sum_{i+j+k=w}
 \lambda\bigl([I^A(i,j,k{;\tau})+I^A(j,i,k{;\tau})+I^A(j,k,i{;\tau})]\bigr)
 X^{i-1}Y^{j-1}Z^{k-1}\\
 &\quad=0.
\end{aligned}
\]
Thus $P$ satisfies \eqref{eq:FSh-shuffle}.

To prove \eqref{eq:FSh-Fay}, we calculate
$\rho(a_i a_j b_k)$ for $i+j+k=w$.
Let $\mathcal J_w$ be the $\mathbb Q$-linear space
\[
 \mathcal J_w:=
 \bigl\langle (i)\shuffle(j,k)
 \mid i,j,k\geq0,\ i+j+k=w\bigr\rangle_{\mathbb Q}.
\]
By Proposition~\ref{prop:even-leading}, we have
\[
 I^A(\mathcal J_w{;\tau})\subset E_w^{\leq2}.
\]
Hence it suffices to calculate $\rho(a_i a_j b_k)$
modulo $\mathcal J_w$.

For a word $U=x_1\cdots x_r$, write
\[
 T_\bullet(U)
 =\sum_{V,\bm{j}}c^\bullet_{V,\bm{j}}(U)\,V\otimes \bm{j}
 \qquad(\bullet=\mathrm v,\mathrm d),
\]
and put
\[
\begin{aligned}
 B_{\mathrm v}(U)&:=\sum_{|V|=r}
 c^{\mathrm v}_{V,\emptyset}(U)\,\bar V,\\
 B_{\mathrm d}(U)&:=\sum_{|V|=r}
 c^{\mathrm d}_{V,\emptyset}(U)\,\bar V.
\end{aligned}
\]
By \eqref{eq:T}, we have
$B_{\mathrm v}(1)=B_{\mathrm d}(1)=\emptyset$ and
\[
\begin{aligned}
 B_{\mathrm v}(U)
 &=\sum_{m\geq0}B_{\mathrm v}(P_m(U))(m)
   +(-1)^{k_r+1}\eta_r
    B_{\mathrm v}(x_1\cdots x_{r-1})(k_r),\\
 B_{\mathrm d}(U)
 &=\sum_{m\geq0}B_{\mathrm d}(P_m(U))(m)
   +(1-\eta_r)
    B_{\mathrm d}(x_1\cdots x_{r-1})(k_r),
\end{aligned}
\]
where the products on the right-hand sides are
concatenations of indices.
In particular,
\[
 B_{\mathrm v}(a_k)=0,\qquad
 B_{\mathrm v}(b_k)=\bigl((-1)^k+(-1)^{k+1}\bigr)(k)=0.
\]
Since $P_m$ decreases the length by one, induction on
the length of $U$ gives $B_{\mathrm v}(U)=0$ for every nonempty word $U$.

By \eqref{eq:Sv} and \eqref{eq:Sd}, the length-$r$
components of $S_{\mathrm v}T_{\mathrm v}(U)$ and
$S_{\mathrm d}T_{\mathrm d}(U)$ are respectively
\[
 \sum_{|V|+|\bm{j}|=r}
 c^{\mathrm v}_{V,\bm{j}}(U)(\bar V\shuffle \bm{j})
 \qquad\text{and}\qquad B_{\mathrm d}(U).
\]
In the first sum, the term with $V=1$ is $\bar U$,
and the sum of the terms with $\bm{j}=\emptyset$ is $B_{\mathrm v}(U)=0$.
For $r=3$ and $\wt(U)=w$, the remaining terms belong
to $\mathcal J_w$. Thus
\begin{equation}
 \rho(U)\equiv\bar U-B_{\mathrm d}(U)\pmod{\mathcal J_w}.
 \label{eq:rho-mod-shuffle}
\end{equation}

We now calculate $B_{\mathrm d}(a_i a_j b_k)$ by using
the generating series
\[
 a(u)=\sum_{k\geq0}a_ku^{k-1},\qquad
 b(u)=\sum_{k\geq0}b_ku^{k-1},\qquad
 e(u)=\sum_{k\geq0}(k)u^{k-1}.
\]
All identities below are understood weight by weight,
and products of indices are taken with respect to
concatenation.
By the above recursive formula for $B_{\mathrm d}$, we have
\[
 B_{\mathrm d}(a(u))=e(u),\qquad
 B_{\mathrm d}(b(u))=-e(-u),\qquad
 B_{\mathrm d}(a(u)a(v))=e(u)e(v).
\]
Moreover, by \eqref{eq:C} and the binomial theorem,
\[
\begin{aligned}
 &\sum_{i,j,m\geq0}
 C_m(i,j)\otimes(m)u^{i-1}v^{j-1}\\
 &\quad=-a(u+v)\otimes e(-v)
       +b(u+v)\otimes e(u)
       +\frac{a_0-b_0}{u+v}\otimes e(u).
\end{aligned}
\]
Since $C_m(i,0)=\delta_{m,0}a_i$, we have
\[
 B_{\mathrm d}(a_0)=B_{\mathrm d}(b_0),\qquad
 B_{\mathrm d}(a_i a_0)=B_{\mathrm d}(a_i b_0).
\]
Hence the recursive formula for $B_{\mathrm d}$ gives
\[
\begin{aligned}
 B_{\mathrm d}(a(u)b(v))
 &=-B_{\mathrm d}(a(u+v))e(-v)+B_{\mathrm d}(b(u+v))e(u)\\
 &=-e(u+v)e(-v)-e(-u-v)e(u)
\end{aligned}
\]
and
\[
\begin{aligned}
 B_{\mathrm d}(a(u)a(v)b(t))
 &=-B_{\mathrm d}(a(u)a(v+t))e(-t)
   +B_{\mathrm d}(a(u)b(v+t))e(v)\\
 &=-e(u)e(v+t)e(-t)\\
 &\quad-e(u+v+t)e(-v-t)e(v)
       -e(-u-v-t)e(u)e(v).
\end{aligned}
\]
It follows from \eqref{eq:rho-mod-shuffle} that
\[
\begin{aligned}
 &\sum_{i+j+k=w}\rho(a_i a_j b_k)
    u^{i-1}v^{j-1}t^{k-1}\\
 &\quad\equiv
 \sum_{i+j+k=w}\bigl(
     (i,j,k)u^{i-1}v^{j-1}t^{k-1}\\
 &\qquad
     +(i,j,k)u^{i-1}(v+t)^{j-1}(-t)^{k-1}\\
 &\qquad
     +(i,j,k)(u+v+t)^{i-1}(-v-t)^{j-1}v^{k-1}\\
 &\qquad
     +(i,j,k)(-u-v-t)^{i-1}u^{j-1}v^{k-1}
 \bigr)
 \pmod{\mathcal J_w\otimes_{\mathbb Q}\mathbb Q(u,v,t)}.
\end{aligned}
\]
Applying the map $(i,j,k)\longmapsto\lambda([I^A(i,j,k{;\tau})])$
to both sides, we obtain
\[
\begin{aligned}
 &P(u,v,t)+P(u,v+t,-t)\\
 &\quad+P(u+v+t,-v-t,v)+P(-u-v-t,u,v)\\
 &=\sum_{i+j+k=w}
 \lambda([I^A(\rho(a_i a_j b_k){;\tau})])
 u^{i-1}v^{j-1}t^{k-1}\\
 &=0,
\end{aligned}
\]
where the last equality follows from
Proposition~\ref{prop:even-leading}.
Thus $P$ satisfies \eqref{eq:FSh-Fay}.

Finally, since $E_w^{\leq3}/E_w^{\leq2}$ is spanned by
the classes $[I^A(i,j,k{;\tau})]$ with $i+j+k=w$,
the map is injective.
\end{proof}
\section{\texorpdfstring{{The dimension formula}}{The dimension formula}}
\label{sec:length-three-lower}
In this section, we construct a subspace
$\mathcal G_{2n}\subseteq\mathrm{FSh}_3(2n)$ such that
\[
 \dim_{\mathbb Q}\mathcal G_{2n}
 \leq D_{2n}^3
 \leq\dim_{\mathbb Q}\mathrm{FSh}_3(2n).
\]
We first prove the lower bound and treat $n=0,1,2$ in
Subsection~\ref{subsec:space-Gw}.
For $n\geq3$, we prove
$\mathcal G_{2n}=\mathrm{FSh}_3(2n)$
by studying the image of the residue map in
Subsection~\ref{subsec:residue} and its kernel
\[
 \mathcal F_{2n}
 :=\mathrm{FSh}_3(2n)\cap\mathbb Q[X,Y,Z]
\]
in Subsection~\ref{subsec:polynomial-part}.
We complete the proof of the dimension formula in
Subsection~\ref{subsec:dimension-formula}.

\subsection{\texorpdfstring{{The space $\mathcal G_w$}}{The space G\string_w}}
\label{subsec:space-Gw}
For even $A\geq-2$, put
\[
\begin{aligned}
 (\mathcal T_A F)(x,y,z)
 :={}&x^AF(y,z)-z^AF(x,y)\\
 &+(y^A-x^A)F(x+y,z)+(z^A-y^A)F(x,y+z),
\end{aligned}
\]
and define
\[
\begin{aligned}
 F_{B,C}(x,y)
 &:=x^B\{y^C-(x+y)^C\}
   -y^B\{x^C-(x+y)^C\},\\
 S_{A,B,C}&:=\mathcal T_A F_{B,C}.
\end{aligned}
\]
For even $w\geq0$, let
\[
 \mathcal G_w:=
 \left\langle S_{A,B,C} \ \middle|\
 \begin{array}{l}
 A,B\in\{-2,0,2,\ldots\},\\
 C\in\{-1,1,3,\ldots\},\quad A+B+C=w-3
 \end{array}
 \right\rangle_{\mathbb Q}.
\]
Let $\mathcal G_w^+$ be the subspace generated by those
$S_{A,B,C}$ with $A,B,C\geq0$.

\begin{proposition}
\label{prop:length-three-eisenstein-bound}
For even $w\geq0$, we have
\[
 \mathcal G_w\subseteq\mathrm{FSh}_3(w),
 \qquad
 \dim_{\mathbb Q}\mathcal G_w\leq D_w^3.
\]
\end{proposition}

\begin{proof}
We show that each $S_{A,B,C}$ belongs to the image of
the injection in Proposition~\ref{prop:FSh-duality}.
Put
\[
 I_r(x_1,\ldots,x_r;\tau)
 :=\sum_{k_1,\ldots,k_r\geq0}
 I^A(k_1,\ldots,k_r;\tau)
 x_1^{k_1-1}\cdots x_r^{k_r-1}.
\]
Recall that
(cf.~\cite[Proposition~2.4(1)]{Mat17})
\[
 I^A(k{;\tau})=
 \begin{cases}
 -2\zeta(k),&k\text{ even},\\
 0,&k\text{ odd},
 \end{cases}
\]
where $\zeta(0)=-1/2$.

{
Enriquez's differential equation~\cite[Theorem~3.10]{E2} gives
}
\[
\begin{aligned}
 2\pi i\,\partial_\tau I_3
 &=\sum_{A=-2,0,2,\ldots}
 (A+1)G_{A+2}\mathcal T_A I_2,\\
 2\pi i\,\partial_\tau I_2
 &=\sum_{\substack{B=-2,0,2,\ldots\\
                  C=-1,1,3,\ldots}}
 (B+1)G_{B+2}I^A(C+1{;\tau})F_{B,C}.
\end{aligned}
\]
Here $G_0=-1$ and
\[
 G_{2k}(\tau)=2\zeta(2k)
 +\frac{2(2\pi i)^{2k}}{(2k-1)!}
 \sum_{m\geq1}\sigma_{2k-1}(m)e^{2\pi i m\tau}
 \qquad(k\geq1).
\]

{Fix $\tau_0\in\mathfrak h$ and put}
\[
\begin{aligned}
 J_A(\tau)
 &:=\frac{1}{2\pi i}\int_{\tau_0}^{\tau}
 G_{A+2}(\tau_1)\,d\tau_1,\\
 J_{A,B}(\tau)
 &:=\frac{1}{2\pi i}\int_{\tau_0}^{\tau}
 G_{A+2}(\tau_1)J_B(\tau_1)\,d\tau_1.
\end{aligned}
\]
Integrating the differential equations successively
and taking the homogeneous part of degree $w-3$,
we obtain
\[
\begin{aligned}
 &\sum_{i+j+k=w}I^A(i,j,k;\tau)
 x^{i-1}y^{j-1}z^{k-1}\\
 &\quad\equiv
 \sum_{\substack{A,B,C\\A+B+C=w-3}}
 (A+1)(B+1)I^A(C+1{;\tau})
 S_{A,B,C}(x,y,z)J_{A,B}(\tau)\\
 &\qquad\pmod{\langle 1,J_A(\tau)
 \mid A=-2,0,2,\ldots\rangle_{\mathbb C(x,y,z)}}.
\end{aligned}
\]

{
The iterated Eisenstein integrals are linearly independent over
$\mathbb C$ by~\cite[Corollary~2.9]{LMS21}.
We may therefore extract the
coefficient $[J_{A,B}]f$ of $J_{A,B}(\tau)$ in the expansion of $f$.
For fixed $A,B$, only $C=w-3-A-B$ can contribute.
Thus, for each triple $(A,B,C)$ in the definition of $\mathcal G_w$,
we have
}
\[
\begin{aligned}
 &\sum_{i+j+k=w}
 [J_{A,B}]I^A(i,j,k;\tau)
 x^{i-1}y^{j-1}z^{k-1}\\
 &\qquad=(A+1)(B+1)I^A(C+1{;\tau})S_{A,B,C}(x,y,z).
\end{aligned}
\]

The differential equation for $I_2$ shows that
$[J_{A,B}]$ vanishes on $E_w^{\leq2}$.
Moreover, $I^A(C+1{;\tau})=-2\zeta(C+1)\neq0$.
Hence the map
\[
\begin{aligned}
 \lambda_{A,B}:E_w^{\leq3}/E_w^{\leq2}
 &\longrightarrow\mathbb Q,\\
 [f]&\longmapsto
 \frac{[J_{A,B}]f}{(A+1)(B+1)I^A(C+1{;\tau})}
\end{aligned}
\]
is well-defined and takes rational values by the above
coefficient formula.
Its image under the injection in
Proposition~\ref{prop:FSh-duality} is
\[
 \sum_{i+j+k=w}
 \lambda_{A,B}([I^A(i,j,k{;\tau})])
 x^{i-1}y^{j-1}z^{k-1}
 =S_{A,B,C}.
\]
This concludes the proof.
\end{proof}

\paragraph{Small weights.}
We prove Theorem~\ref{thm:all-even-closed-dimension} for $n=0,1,2$.
First, we prove the upper bounds.
Let $V_w$ be the space of Laurent polynomials
\[
 P(X,Y,Z)=
 \sum_{\substack{i,j,k\geq0\\i+j+k=w}}
 c_{i,j,k}X^{i-1}Y^{j-1}Z^{k-1}
 \qquad(c_{i,j,k}\in\mathbb Q)
\]
satisfying \eqref{eq:FSh-shuffle}.
The symmetric group $S_3$ acts on
$\{(i,j,k)\in\mathbb Z_{\geq0}^3\mid i+j+k=w\}$.
For each orbit $S_3\cdot(i,j,k)$, we have
\[
 c_{i,j,k}=c_{k,j,i},\qquad
 c_{j,i,k}=c_{k,i,j},\qquad
 c_{i,k,j}=c_{j,k,i}
\]
by \eqref{eq:FSh-reversal}.
Under these equalities, \eqref{eq:FSh-shuffle} is equivalent to
\[
 c_{i,j,k}+c_{j,i,k}+c_{i,k,j}=0.
\]
Thus the contribution of each orbit to $\dim V_w$ is
\[
 \begin{cases}
  2,&i,j,k\text{ are distinct},\\
  1,&\text{exactly two of }i,j,k\text{ are equal},\\
  0,&i=j=k.
 \end{cases}
\]
Hence
\[
 \dim V_0=0,\qquad
 \dim V_2=1+1=2,\qquad
 \dim V_4=1+2+1+1=5.
\]
Let $\mathcal D P$ denote the left-hand side of
\eqref{eq:FSh-Fay}. Then
\[
 \mathrm{FSh}_3(w)=\ker(\mathcal D|_{V_w}).
\]
For the elements
\[
\begin{aligned}
 P_1&=\frac{YZ}{X}+\frac{XY}{Z}-2\frac{XZ}{Y},\\
 P_2&=\frac{Z^3}{XY}+\frac{X^3}{YZ}-2\frac{Y^3}{XZ}
\end{aligned}
\]
of $V_4$, we have
\[
 \begin{pmatrix}
 (\mathcal D P_1)(1,1,1)&(\mathcal D P_2)(1,1,1)\\
 (\mathcal D P_1)(1,2,1)&(\mathcal D P_2)(1,2,1)
 \end{pmatrix}
 =
 \begin{pmatrix}
 -4&-20\\
 9&0
 \end{pmatrix}.
\]
Thus $\mathcal D P_1$ and $\mathcal D P_2$ are
linearly independent, and hence
\[
 \dim\mathrm{FSh}_3(4)\leq\dim V_4-2=3.
\]
By \eqref{eq:B-FSh}, we obtain
\[
 D_0^3=0,\qquad D_2^3\leq2,\qquad D_4^3\leq3.
\]
Next, we prove the lower bounds.
For a rational function $P(x,y,z)$, let
$\operatorname{Res}_{x=0}P$ denote the coefficient of
$x^{-1}$ in its Laurent expansion at $x=0$.
By the definitions of $\mathcal T_A$ and $F_{B,C}$,
we have
\[
\begin{aligned}
 \operatorname{Res}_{x=0}S_{0,0,-1}
 &=1,\\
 \operatorname{Res}_{x=0}S_{-2,2,-1}
 &=1-4\frac yz+2\frac zy.
\end{aligned}
\]
Since these residues are linearly independent,
we have $\dim\mathcal G_2\geq2$.
Similarly, we have
\[
\begin{aligned}
 S_{0,0,1}&=x-2y+z,\\
 \operatorname{Res}_{x=0}S_{-2,2,1}
 &=3y^2,\\
 \operatorname{Res}_{x=0}S_{-2,4,-1}
 &=-8\frac{y^3}{z}+4\frac{z^3}{y}
   -2y^2-2yz+6z^2.
\end{aligned}
\]
Since the two residues are linearly independent and
$S_{0,0,1}$ is a nonzero polynomial, the elements
$S_{0,0,1},S_{-2,2,1},S_{-2,4,-1}$ are linearly
independent. Hence $\dim\mathcal G_4\geq3$.
Combining these bounds with
Proposition~\ref{prop:length-three-eisenstein-bound},
we obtain
\[
 2\leq\dim\mathcal G_2\leq D_2^3\leq2,\qquad
 3\leq\dim\mathcal G_4\leq D_4^3\leq3.
\]
This proves the theorem for $n=0,1,2$.
\subsection{The residue map}
\label{subsec:residue}
From now on, assume $n\geq3$.
{
Our aim is to show that every residue at $X=0$ of an element of
$\mathrm{FSh}_3(2n)$ is already attained on $\mathcal G_{2n}$
(Proposition~\ref{thm:length-three-full-residue}).
Put $w=2n$. For $P\in\mathrm{FSh}_3(2n)$, set
}
\[
 h_P(x,y):=\operatorname{Res}_{X=0}P(X,x,y).
\]
By \eqref{eq:FSh-shuffle} and \eqref{eq:FSh-reversal},
we have
\begin{equation}
\label{eq:residue-shuffle}
\begin{aligned}
 \operatorname{Res}_{Z=0}P(x,y,Z)&=h_P(y,x),\\
 \operatorname{Res}_{Y=0}P(x,Y,y)&=-h_P(x,y)-h_P(y,x).
\end{aligned}
\end{equation}
{
Thus $h_P=0$ if and only if $P$ is a polynomial, since the only
possible poles are simple poles along the coordinate hyperplanes.
In particular, the kernel of $P\mapsto h_P$ is $\mathcal F_{2n}$.
}
Taking the residue at $X=0$ in \eqref{eq:FSh-Fay},
we obtain
\begin{equation}
\label{eq:residue-fay}
 h_P(x,y)+h_P(x+y,-y)-h_P(-x-y,x)-h_P(x,-x-y)=0.
\end{equation}
Moreover, writing
\[
 h_P(x,y)=\sum_{j=0}^w h_jx^{j-1}y^{w-j-1},
\]
and comparing the coefficients of $X^{-1}Y^{-1}Z^{w-1}$
in \eqref{eq:FSh-shuffle}, we obtain
\begin{equation}
\label{eq:corner-residue}
 h_w=-2h_0.
\end{equation}
Since $XYZP$ is a polynomial, \eqref{eq:residue-shuffle}
also gives
\begin{equation}
\label{eq:residue-kernel}
 \ker(\operatorname{Res}_{X=0}|_{\mathrm{FSh}_3(2n)})
 =\mathcal F_{2n}.
\end{equation}

We have the following commutative diagram with exact rows:
\begin{equation}
\label{diag:residue}
\begin{tikzcd}[column sep=22pt, row sep=large]
0 \arrow[r] &
\mathcal G_{2n}\cap\mathcal F_{2n}
  \arrow[r]\arrow[d,hook] &
\mathcal G_{2n}
  \arrow[r,"\operatorname{Res}_{X=0}"{font=\scriptsize}]\arrow[d,hook] &
\operatorname{Res}_{X=0}\mathcal G_{2n}
  \arrow[r]\arrow[d,hook] &
0\\
0 \arrow[r] &
\mathcal F_{2n}\arrow[r] &
\mathrm{FSh}_3(2n)
  \arrow[r,"\operatorname{Res}_{X=0}"{font=\scriptsize}] &
\operatorname{Res}_{X=0}\mathrm{FSh}_3(2n)
  \arrow[r] &
0.
\end{tikzcd}
\end{equation}
To prove $\mathcal G_{2n}=\mathrm{FSh}_3(2n)$,
it suffices to show that the left and right vertical maps
are surjective.
In this subsection, we prove the surjectivity of the right map
and determine the dimension of the residue space.
In Subsection~\ref{subsec:polynomial-part}, we treat the
left map by proving $\mathcal G_{2n}^+=\mathcal F_{2n}$.

We prepare some results on homogeneous polynomials in two variables.
Put $H_e=\mathbb Q[x,y]_e$ and $t=-x-y$.
The symmetric group $S_3$ acts on $H_e$ by permuting
$x,y,t$. Let $\mathcal A_e$ be its alternating subspace.

\begin{lemma}
\label{lem:S3-dimensions}
For distinct transpositions $s,u\in S_3$, we have
\[
 \operatorname{rank}((1-s)(1+u)|_{H_e})
 =
 \operatorname{rank}((1+s)(1-u)|_{H_e})
 =\left\lfloor\frac{e+2}{3}\right\rfloor.
\]
Moreover, $\dim\mathcal A_{2j}=\lfloor j/3\rfloor$.
\end{lemma}

\begin{proof}
Let $\mathbf{1}$, $\mathrm{sgn}$ and $V$ denote the trivial,
sign and standard representations of $S_3$, respectively.
Write
\[
 H_e\simeq
 \mathbf{1}^{\oplus\alpha_e}\oplus
 \mathrm{sgn}^{\oplus\beta_e}\oplus
 V^{\oplus\gamma_e}.
\]
Since a three-cycle has eigenvalues $\omega,\omega^2$ on $H_1$,
where $\omega$ is a primitive third root of unity, its trace $\chi_e$
on $H_e$ is
\[
 \chi_e=\sum_{k=0}^e\omega^{e+k}
 =
 \begin{cases}
 1,&e\equiv0\pmod3,\\
 -1,&e\equiv1\pmod3,\\
 0,&e\equiv2\pmod3.
 \end{cases}
\]
Comparing dimensions and traces, we have
\[
 \alpha_e+\beta_e+2\gamma_e=e+1,\qquad
 \alpha_e+\beta_e-\gamma_e=\chi_e.
\]
Hence
\[
 \gamma_e=\frac{e+1-\chi_e}{3}
 =\left\lfloor\frac{e+2}{3}\right\rfloor.
\]
Both operators $(1-s)(1+u)$ and $(1+s)(1-u)$ have rank one on $V$ and vanish on
$\mathbf{1}$ and $\mathrm{sgn}$.
Thus their ranks on $H_e$ are equal to $\gamma_e$.
Since a transposition has trace $1$ on $H_{2j}$, we have
$\alpha_{2j}-\beta_{2j}=1$. Combining this with the above equations,
we obtain
\[
 \dim\mathcal A_{2j}
 =\beta_{2j}
 =\frac{2j+1-3+2\chi_{2j}}6
 =\left\lfloor\frac j3\right\rfloor.
\]
\end{proof}

Let $s_{12},s_{23}$ interchange $x,y$ and $y,t$, respectively.
Put
\[
 \mathsf Q=(1-s_{12})(1+s_{23}),\qquad
 \mathsf Q'=(1+s_{12})(1-s_{23}),
\]
where operators act from right to left.
For odd $e\geq1$, put
\[
 \mathcal B_e:=
 \langle F_{B,C}\mid
 B+C=e,\ B\geq0\text{ even},\
 C\geq1\text{ odd}\rangle_{\mathbb Q}.
\]

\begin{lemma}
\label{lem:binary-polynomial-generation}
\begin{enumerate}[label=(\arabic*)]
\item For odd $e\geq1$, we have
\[
\begin{aligned}
 \mathcal B_e=\mathsf QH_e
 =\{F\in H_e\mid{}&
 F(y,x)=-F(x,y),\\
 &F(x,y)+F(y,t)+F(t,x)=0\}.
\end{aligned}
\]
In particular, $\dim\mathcal B_e=\lfloor(e+2)/3\rfloor$.

\item For odd $e\geq3$, we have
\[
 \mathsf Q'H_e
 =
 \bigl\langle
 \mathsf Q'(x^{e-j}y^j)
 \mid 2\leq j\leq e-1,\ j\text{ even}
 \bigr\rangle_{\mathbb Q}.
\]

\item For even $e\geq0$, we have
\[
 \mathcal A_e
 =
 \bigl\langle
 h(x,y)+h(y,t)+h(t,x)
 \mid A,B\geq0\text{ even},\ A+B=e
 \bigr\rangle_{\mathbb Q},
\]
where $h(x,y)=x^Ay^B-x^By^A$.
\end{enumerate}
\end{lemma}

\begin{proof}
First, let $[y^e]\in H_e^*$ denote the linear functional
taking the coefficient of $y^e$. We show that if
$\mu\in H_e^*$ satisfies
\[
 \mu(F(x,-x-y))=\mu(F(x,-y))
 \qquad(F\in H_e),
\]
then $\mu=\mu(y^e)[y^e]$.
Replacing $F(x,y)$ by $F(x,-y)$, we obtain
\[
 \mu(F(x,y+x))=\mu(F(x,y)).
\]
By iteration, we have
\[
 \mu(F(x,y+ax))=\mu(F(x,y))
 \qquad(a\in\mathbb Z).
\]
Since both sides are polynomials in $a$, the equality
holds for every $a\in\mathbb Q$.
For $e>0$, differentiating at $a=0$ gives
\[
 \mu(x\partial_yF)=0
 \qquad(F\in H_e).
\]
Since $x\partial_yH_e=xH_{e-1}$ and
$H_e=xH_{e-1}\oplus\mathbb Qy^e$, we obtain
$\mu=\mu(y^e)[y^e]$. The case $e=0$ is immediate.

For (1), note that $F_{B,C}=\mathsf Q(x^By^C)$,
so that $\mathcal B_e\subseteq\mathsf QH_e$.
Let $\lambda\in(\mathsf QH_e)^*$ vanish on $\mathcal B_e$.
Since $\mathsf Qs_{23}=\mathsf Q$,
the functional $\lambda\circ\mathsf Q$ is fixed by $s_{23}$.
It is also fixed by $y\mapsto-y$, since it vanishes
on every monomial $x^By^C$ with $C$ odd.
By the above argument, $\lambda\circ\mathsf Q$
is a multiple of $[y^e]$.
Since $(\lambda\circ\mathsf Q)(y^e)=0$,
we obtain $\lambda\circ\mathsf Q=0$, and hence $\lambda=0$.
Thus $\mathcal B_e=\mathsf QH_e$.
The two equations in (1) are equivalent to
\[
 (1+s_{12})F=0,\qquad (1+r+r^2)F=0,
\]
where $r=(123)$.
On the trivial and sign representations, we have
$1+r+r^2=3$, so the only common solution is zero.
On the standard representation $V$, we have
$1+r+r^2=0$, so the common solution space is
\[
 \{F\in V\mid s_{12}F=-F\}.
\]
On the other hand, $\mathsf Q$ vanishes on the trivial
and sign representations.
Since $s_{12}\mathsf Q=-\mathsf Q$, we have
\[
 \mathsf QV\subseteq\{F\in V\mid s_{12}F=-F\}.
\]
Both spaces are one-dimensional, so they coincide.
Thus, by the irreducible decomposition of $H_e$, we have
\[
 \mathcal B_e=\mathsf QH_e
 =\ker(1+s_{12})\cap\ker(1+r+r^2).
\]
Finally, Lemma~\ref{lem:S3-dimensions} gives
\[
 \dim\mathcal B_e
 =\operatorname{rank}(\mathsf Q|_{H_e})
 =\left\lfloor\frac{e+2}{3}\right\rfloor.
\]

For (2), let $\lambda\in(\mathsf Q'H_e)^*$ vanish on
the stated generators.
Since $\mathsf Q'(x^e)=0$,
the functional $\lambda\circ\mathsf Q'$ vanishes
on every monomial $x^{e-j}y^j$ with $j$ even.
Thus, for every $F\in H_e$, we have
\[
 (\lambda\circ\mathsf Q')(F(x,-y))
 =-(\lambda\circ\mathsf Q')(F(x,y)).
\]
Since $\mathsf Q's_{23}=-\mathsf Q'$, we also have
\[
 (\lambda\circ\mathsf Q')(F(x,t))
 =-(\lambda\circ\mathsf Q')(F(x,y)).
\]
Thus, by the above argument, we obtain
\[
 \lambda\circ\mathsf Q'
 =(\lambda\circ\mathsf Q')(y^e)[y^e].
\]
However, $\mathsf Q'$ annihilates the alternating polynomial
\[
 (x-y)(y-t)(t-x)(x^2+xy+y^2)^{(e-3)/2},
\]
whose coefficient of $y^e$ is $2$.
Hence $(\lambda\circ\mathsf Q')(y^e)=0$,
so that $\lambda\circ\mathsf Q'=0$ and therefore $\lambda=0$.

For (3), let
\[
 \operatorname{Alt}
 :=\frac16\sum_{\sigma\in S_3}
 \operatorname{sgn}(\sigma)\sigma
\]
be the alternating projection on $H_e$.
The stated generators are $6\operatorname{Alt}(x^Ay^B)$.
Let $\lambda\in\mathcal A_e^*$ vanish on these generators.
Since $e$ is even, $\lambda\circ\operatorname{Alt}$
vanishes on every monomial $x^Ay^B$ with $B$ even.
Thus, for every $F\in H_e$, we have
\[
 (\lambda\circ\operatorname{Alt})(F(x,-y))
 =-(\lambda\circ\operatorname{Alt})(F(x,y)).
\]
Since $\operatorname{Alt}s_{23}=-\operatorname{Alt}$,
we also have
\[
 (\lambda\circ\operatorname{Alt})(F(x,t))
 =-(\lambda\circ\operatorname{Alt})(F(x,y)).
\]
Thus, by the above argument, we obtain
\[
 \lambda\circ\operatorname{Alt}
 =(\lambda\circ\operatorname{Alt})(y^e)[y^e].
\]
Since $(\lambda\circ\operatorname{Alt})(y^e)=0$,
we obtain $\lambda\circ\operatorname{Alt}=0$,
and hence $\lambda=0$.
\end{proof}

\begin{proposition}
\label{thm:length-three-full-residue}
We have
\[
 \operatorname{Res}_{X=0}\mathcal G_{2n}
 =\operatorname{Res}_{X=0}\mathrm{FSh}_3(2n),
\]
and
\[
 \dim\operatorname{Res}_{X=0}\mathrm{FSh}_3(2n)
 =\left\lceil\frac{4n}{3}\right\rceil.
\]
\end{proposition}

\begin{proof}
Put $d=2n-2$. We prove
\[
 \dim\operatorname{Res}_{X=0}\mathrm{FSh}_3(2n)
 \leq\left\lceil\frac{4n}{3}\right\rceil
 \leq\dim\operatorname{Res}_{X=0}\mathcal G_{2n}.
\]

By \eqref{eq:corner-residue}, we have
\[
 \dim\frac{\operatorname{Res}_{X=0}\mathrm{FSh}_3(2n)}
 {\operatorname{Res}_{X=0}\mathrm{FSh}_3(2n)\cap H_d}
 \leq1.
\]
For $P\in\mathrm{FSh}_3(2n)$ with $h_P\in H_d$, equation
\eqref{eq:residue-fay} is equivalent to
\[
 (1+s_{13})(1-s_{23})h_P=0.
\]
Thus, by Lemma~\ref{lem:S3-dimensions}, we have
\[
\begin{aligned}
 \dim\operatorname{Res}_{X=0}\mathrm{FSh}_3(2n)
 &\leq1+\dim\ker((1+s_{13})(1-s_{23})|_{H_d})\\
 &=d+2-\left\lfloor\frac{d+2}{3}\right\rfloor=\left\lceil\frac{4n}{3}\right\rceil.
\end{aligned}
\]

For the reverse inequality, put
$r_F(y)=\operatorname{Res}_{X=0}F(X,y)$.
By the definition of $\mathcal T_{-2}$, we have
\[
\begin{aligned}
 \operatorname{Res}_{X=0}(\mathcal T_{-2}F)(X,x,y)
 ={}&-\partial_1F(x,y)-y^{-2}r_F(x)\\
 &+(y^{-2}-x^{-2})r_F(x+y).
\end{aligned}
\]
For $F\in\mathcal B_{d+1}$, we have
$\mathcal T_{-2}F\in\mathcal G_{2n}$ by definition.
Since $r_F=0$, we obtain
\[
 -\partial_1F
 =\operatorname{Res}_{X=0}\mathcal T_{-2}F
 \in\operatorname{Res}_{X=0}\mathcal G_{2n}.
\]
Since $\partial_1F\in H_d$, it follows that
\[
 \partial_1\mathcal B_{d+1}
 \subseteq\operatorname{Res}_{X=0}\mathcal G_{2n}\cap H_d.
\]
Since $\partial_1$ is injective on antisymmetric
polynomials, Lemma~\ref{lem:binary-polynomial-generation}(1) gives
\[
 \dim\partial_1\mathcal B_{d+1}
 =\dim\mathcal B_{d+1}
 =\left\lfloor\frac{2n+1}{3}\right\rfloor.
\]

For even $A,B\geq2$ with $A+B=d$, put
\[
\begin{aligned}
 g_A(x,y)
 &:=\operatorname{Res}_{X=0}S_{A,B,-1}(X,x,y)\\
 &=y^Ax^B+(x^A-y^A)(x+y)^B.
\end{aligned}
\]
We next prove that
\[
 \dim\frac{\operatorname{Res}_{X=0}\mathcal G_{2n}\cap H_d}
 {\partial_1\mathcal B_{d+1}}
 \geq\left\lfloor\frac{2n-1}{3}\right\rfloor.
\]
To this end, consider the linear map
\[
\begin{aligned}
 \varphi:H_d&\longrightarrow H_{d-1},\\
 h&\longmapsto(\partial_2h)(x,y)+(\partial_2h)(y,x).
\end{aligned}
\]
By the antisymmetry of $F\in\mathcal B_{d+1}$, we have
\[
 \varphi(\partial_1F)
 =(\partial_2\partial_1F)(x,y)
  +(\partial_2\partial_1F)(y,x)=0.
\]
Thus $\varphi$ induces a linear map
\[
 \frac{\operatorname{Res}_{X=0}\mathcal G_{2n}\cap H_d}
 {\partial_1\mathcal B_{d+1}}
 \longrightarrow H_{d-1}.
\]
On the other hand, we have
\[
\begin{aligned}
 \varphi(g_A/A)
 &=x^{A-1}y^B+y^{A-1}x^B
   -(x^{A-1}+y^{A-1})(x+y)^B\\
 &=\mathsf Q'(x^{A-1}y^B).
\end{aligned}
\]
By Lemma~\ref{lem:binary-polynomial-generation}(2),
the image of the induced map contains $\mathsf Q'H_{d-1}$.
Hence, by Lemma~\ref{lem:S3-dimensions}, we obtain
\[
 \dim\frac{\operatorname{Res}_{X=0}\mathcal G_{2n}\cap H_d}
 {\partial_1\mathcal B_{d+1}}
 \geq\dim\mathsf Q'H_{d-1}
 =\left\lfloor\frac{2n-1}{3}\right\rfloor.
\]
Consequently,
\[
 \dim(\operatorname{Res}_{X=0}\mathcal G_{2n}\cap H_d)
 \geq\left\lfloor\frac{2n+1}{3}\right\rfloor
     +\left\lfloor\frac{2n-1}{3}\right\rfloor.
\]

Finally, let $F=F_{2n,-1}$. By definition, we have
$\mathcal T_{-2}F\in\mathcal G_{2n}$ and $r_F(y)=-y^{2n}$.
By the above residue formula, we have
\[
 [x^{-1}y^{2n-1}]
 \operatorname{Res}_{X=0}\mathcal T_{-2}F=2n.
\]
Thus $\operatorname{Res}_{X=0}\mathcal T_{-2}F\notin H_d$,
so that
\[
 \operatorname{Res}_{X=0}\mathcal G_{2n}\cap H_d
 \subsetneq\operatorname{Res}_{X=0}\mathcal G_{2n}.
\]
Consequently,
\[
\begin{aligned}
 \dim\operatorname{Res}_{X=0}\mathcal G_{2n}
 &\geq1+\dim(\operatorname{Res}_{X=0}\mathcal G_{2n}\cap H_d)\\
 &\geq1+\left\lfloor\frac{2n+1}{3}\right\rfloor
       +\left\lfloor\frac{2n-1}{3}\right\rfloor=\left\lceil\frac{4n}{3}\right\rceil.
\end{aligned}
\]
\end{proof}

\subsection{The polynomial part}
\label{subsec:polynomial-part}
In this subsection, we prove
$\mathcal G_{2n}^+=\mathcal F_{2n}$.
Put $D=2n-3$.
We first rewrite \eqref{eq:FSh-Fay}
and \eqref{eq:FSh-reversal}.

\begin{lemma}
\label{prop:Fay-normal-form}
Put $\widetilde P(a,b,c)=P(a+b,c-a,a-b)$.
A homogeneous polynomial $P$ of degree $D$ satisfies
\eqref{eq:FSh-Fay} and \eqref{eq:FSh-reversal}
if and only if there exists a homogeneous polynomial
$Q$ of degree $D$, even in its first two variables
and odd in its third variable, such that
\begin{equation}
\label{eq:Fay-normal-form}
 \widetilde P(a,b,c)
 =Q(a,b,c)-Q(b,c,a)-Q(c,b,a).
\end{equation}
The polynomial $Q$ is unique.
\end{lemma}

\begin{proof}
In these coordinates, \eqref{eq:FSh-Fay} and
\eqref{eq:FSh-reversal} become, respectively,
\[
\begin{aligned}
 &\widetilde P(a,b,c)+\widetilde P(b,a,c)
 +\widetilde P(c,a,b)+\widetilde P(-a,-c,b)=0,\\
 &\widetilde P(a,b,c)=\widetilde P(a,-b,c).
\end{aligned}
\]
Since $D$ is odd, the second identity implies that
we can uniquely write
\[
 \widetilde P(a,b,c)=A(a,b,c)+Q(a,b,c),
\]
where $A$ is odd in its first variable and even in the others,
and $Q$ is odd in its third variable and even in the others.
Comparing the terms odd in $c$ in the first identity, we obtain
\[
 A(c,a,b)+Q(a,b,c)+Q(b,a,c)=0.
\]
Hence
\[
 A(a,b,c)=-Q(b,c,a)-Q(c,b,a),
\]
which gives \eqref{eq:Fay-normal-form}.
Conversely, substitution of \eqref{eq:Fay-normal-form}
gives \eqref{eq:FSh-Fay} and \eqref{eq:FSh-reversal}.
The uniqueness of $Q$ follows from the above decomposition.
\end{proof}

Hereafter, we put $w=-x-y-z$ and regard polynomials
in $x,y,z$ as polynomials on $x+y+z+w=0$.

\begin{proposition}
\label{prop:four-variable-representation}
Every $P\in\mathcal F_{2n}$ is uniquely expressed as
\[
 P(x,y,z)=R_P(x,y,z,w)-R_P(y,z,x,w),
\]
where $R_P$ is a homogeneous polynomial of degree $D$
on $x+y+z+w=0$, satisfying
\[
 R_P(y,x,z,w)=-R_P(x,y,z,w),\qquad
 R_P(x,y,w,z)=R_P(x,y,z,w).
\]
Moreover, we have
\begin{equation}
\label{eq:four-variable-inverse}
 2R_P(x,y,z,w)
 =P(x,y,z)-P(y,x,z)-P(x,z,w)+P(y,z,w).
\end{equation}
\end{proposition}

\begin{proof}
If such an $R_P$ exists, then substituting
\[
 P(x,y,z)=R_P(x,y,z,w)-R_P(y,z,x,w)
\]
into the right-hand side of \eqref{eq:four-variable-inverse}
and using the two symmetries of $R_P$ gives
$2R_P(x,y,z,w)$.
Thus it suffices to show that $R_P$ defined by
\eqref{eq:four-variable-inverse} satisfies the required identities.
First, put
\[
\begin{aligned}
 \Delta(x,y,z,w):={}&P(x,y,z)+P(z,w,x)\\
 &+P(y,x,w)+P(w,z,y).
\end{aligned}
\]
In the coordinates
\[
 (x,y,z,w)=(a+b,c-a,a-b,-a-c),
\]
we have
\[
\begin{aligned}
 \Delta(x,y,z,w)
 ={}&\widetilde P(a,b,c)+\widetilde P(a,-b,-c)\\
 &+\widetilde P(-a,c,b)+\widetilde P(-a,-c,-b)
 =0
\end{aligned}
\]
by \eqref{eq:Fay-normal-form}.

By \eqref{eq:four-variable-inverse}, we have
$R_P(y,x,z,w)=-R_P(x,y,z,w)$.
Moreover, by \eqref{eq:FSh-shuffle} and
\eqref{eq:FSh-reversal}, we obtain
\[
\begin{aligned}
 &2\{R_P(x,y,z,w)-R_P(x,y,w,z)\}\\
 &=\Delta(x,y,z,w)-\Delta(y,x,z,w)=0,\\
 &2\{R_P(x,y,z,w)-R_P(y,z,x,w)-P(x,y,z)\}\\
 &=\Delta(x,y,z,w)=0.
\end{aligned}
\]
This proves the assertion.
\end{proof}

On $x+y+z+w=0$, put
\[
 T(x,y,z,w)=(y,-x-y,-w,-y-z).
\]
We have $T^3=1$.
Define a linear map $\mathcal N_D:\mathcal F_{2n}\longrightarrow
 \left({\mathbb Q[x,y,z,w]}/{(x+y+z+w)}\right)_D$ by
\[
 \mathcal N_D(P):=R_P+R_P\circ T+R_P\circ T^2.
\]
Since $\mathcal G_{2n}^+\subseteq\mathcal F_{2n}$,
we have the following commutative diagram with exact rows:
\begin{equation}
\label{diag:cyclic}
\begin{tikzcd}[column sep=22pt, row sep=large]
0 \arrow[r] &
\mathcal G_{2n}^+\cap\ker\mathcal N_D
  \arrow[r]\arrow[d,hook] &
\mathcal G_{2n}^+
  \arrow[r,"\mathcal N_D"]\arrow[d,hook] &
\mathcal N_D(\mathcal G_{2n}^+)
  \arrow[r]\arrow[d,hook] &
0\\
0 \arrow[r] &
\ker\mathcal N_D\arrow[r] &
\mathcal F_{2n}\arrow[r,"\mathcal N_D"] &
\mathcal N_D(\mathcal F_{2n})\arrow[r] &
0.
\end{tikzcd}
\end{equation}
To prove $\mathcal G_{2n}^+=\mathcal F_{2n}$,
it suffices to show that the left and right vertical maps
are surjective.

\paragraph{The kernel of $\mathcal N_D$.}
\begin{proposition}
\label{prop:cyclic-kernel}
The map $P\mapsto R_P$ induces an isomorphism
\begin{equation}
\label{eq:cyclic-kernel-decomposition}
 \ker\mathcal N_D
 \xrightarrow{\sim}
 \mathcal B_D\oplus
 \bigoplus_{\substack{3\leq C\leq D\\C\text{ odd}}}
 \mathcal A_{D-C}(z^C+w^C).
\end{equation}
Moreover, we have $\ker\mathcal N_D\subseteq\mathcal G_{2n}^+$.
\end{proposition}
\begin{proof}
Put $t=-x-y$.
We first show that the sum on the right-hand side of
\eqref{eq:cyclic-kernel-decomposition} is direct.
Suppose that
\[
 U(x,y)+
 \sum_{\substack{3\leq C\leq D\\C\text{ odd}}}
 h_C(x,y)(z^C+w^C)=0,
\]
where $U\in\mathcal B_D$ and $h_C\in\mathcal A_{D-C}$.
Since 
\[
 \deg_z(z^C+(t-z)^C)=C-1,\qquad[z^{C-1}](z^C+(t-z)^C)=Ct\qquad(C\text{ odd}),
\] 
comparing the highest powers of $z$ gives $h_C=0$ for every $C$, and hence $U=0$.

Next, we show that the map in
\eqref{eq:cyclic-kernel-decomposition} is well-defined.
For this, we show that every homogeneous polynomial $R$
of degree $D$ on $x+y+z+w=0$ satisfying
\begin{equation}
\label{eq:cyclic-kernel-conditions}
\left\{
\begin{aligned}
 &R(y,x,z,w)=-R(x,y,z,w),\\
 &R(x,y,w,z)=R(x,y,z,w),\\
 &R+R\circ T+R\circ T^2=0.
\end{aligned}
\right.
\end{equation}
belongs to the right-hand side of
\eqref{eq:cyclic-kernel-decomposition}.
Since $x+y+z+w=0$, we regard $R$ as a polynomial
in $x,y,z$ and denote it by $\widehat R(x,y,z)$.
The third identity reads
\begin{equation}
\label{eq:cyclic-kernel-sum}
 \widehat R(x,y,z)+\widehat R(y,t,z-t)
 +\widehat R(t,x,z+y)=0.
\end{equation}
Interchanging $x,y$ and replacing $z$ by $z-x$,
we obtain, by the antisymmetry of $\widehat R$
in its first two variables,
\[
 \widehat R(x,y,z-x)+\widehat R(t,x,z+y)
 +\widehat R(y,t,z)=0.
\]
Subtracting this identity from
\eqref{eq:cyclic-kernel-sum}, we obtain
\begin{equation}
\label{eq:cyclic-kernel-difference}
 \widehat R(x,y,z)-\widehat R(x,y,z-x)
 =\widehat R(y,t,z)-\widehat R(y,t,z-t).
\end{equation}
We proceed by induction on $\deg_z\widehat R$.
If $\deg_z\widehat R=0$, we write
$\widehat R(x,y,z)=U(x,y)$.
By the antisymmetry of $\widehat R$ and
\eqref{eq:cyclic-kernel-sum}, we have
\[
 U(y,x)=-U(x,y),\qquad
 U(x,y)+U(y,t)+U(t,x)=0.
\]
Hence $U\in\mathcal B_D$ by
Lemma~\ref{lem:binary-polynomial-generation}(1). 
Suppose that $m:=\deg_z\widehat R\geq1$ and put
$h(x,y):=[z^m]\widehat R$. 
By the symmetry of $R$ in its last two variables,
we have $\widehat R(x,y,z)=\widehat R(x,y,t-z)$.
Comparing the coefficients of $z^m$, we see that
$m$ is even. Comparing the coefficients of $z^{m-1}$ in
\eqref{eq:cyclic-kernel-difference}, we obtain 
\[
xh(x,y)=th(y,t).
\] 
Since $x,t$ are relatively prime, $t\mid h(x,y)$.
Moreover, by the antisymmetry of $\widehat R$ and
the above identity, we have
\[
 \frac{h(y,x)}{t}=-\frac{h(x,y)}{t},
 \qquad
 \frac{h(y,t)}{x}=\frac{h(x,y)}{t}.
\]
Hence
\[
 h_{m+1}(x,y):=\frac{h(x,y)}{(m+1)t}
 \in\mathcal A_{D-m-1}.
\]
For odd $C$ with $3\leq C\leq D$ and
$F\in\mathcal A_{D-C}$, the polynomial
$F(x,y)(z^C+w^C)$ satisfies the first two identities
in \eqref{eq:cyclic-kernel-conditions}.  
Moreover, since $F(x,y)=F(y,t)=F(t,x)$
and $C$ is odd, we have
\[
\begin{aligned}
 &F(x,y)(z^C+w^C)+F(y,t)((-w)^C+(-y-z)^C)+F(t,x)((y+z)^C+(-z)^C)\\
 &=F(x,y)\bigl(
 z^C+w^C-w^C-(y+z)^C+(y+z)^C-z^C
 \bigr)=0.
\end{aligned}
\]
Hence the third identity in
\eqref{eq:cyclic-kernel-conditions} also holds.
In particular, the polynomial
\[
 R(x,y,z,w)-h_{m+1}(x,y)(z^{m+1}+w^{m+1})
\]
satisfies \eqref{eq:cyclic-kernel-conditions}.
Since $z^{m+1}+(t-z)^{m+1}$ has degree $m$ in $z$ and
\[
\begin{aligned}
 &[z^m]\{h_{m+1}(x,y)(z^{m+1}+(t-z)^{m+1})\}=(m+1)t h_{m+1}(x,y)=h(x,y),
\end{aligned}
\]
we have
\[
 \deg_z\bigl(
 \widehat R(x,y,z)
 -h_{m+1}(x,y)(z^{m+1}+(t-z)^{m+1})
 \bigr)<m.
\]
By the induction hypothesis,
$
 R(x,y,z,w)-h_{m+1}(x,y)(z^{m+1}+w^{m+1})
$
belongs to the right-hand side of
\eqref{eq:cyclic-kernel-decomposition}.
Since $h_{m+1}\in\mathcal A_{D-m-1}$,
so does $R$.

Finally, since the map in
\eqref{eq:cyclic-kernel-decomposition} is injective by
Proposition~\ref{prop:four-variable-representation},
it suffices to show that its restriction to
$\mathcal G_{2n}^+\cap\ker\mathcal N_D$ is surjective. 
By linearity, we only need to show that each direct
summand on the right-hand side of
\eqref{eq:cyclic-kernel-decomposition}
is contained in the image of the restriction.
For $U\in\mathcal B_D$, put
\[
 P(x,y,z)=U(x,y)-U(y,z)
 =-\mathcal T_0U\in\mathcal G_{2n}^+.
\]
By the uniqueness in Proposition~\ref{prop:four-variable-representation},
we have $R_P=U$.
Thus, by Lemma~\ref{lem:binary-polynomial-generation}(1),
\[
 \mathcal N_D(P)=U(x,y)+U(y,t)+U(t,x)=0.
\]
Next, for even $A,B\geq0$ and odd $C\geq3$ with $A+B+C=D$, put
\[
\begin{aligned}
 h(x,y)&=x^Ay^B-x^By^A,\\
 h_{\mathrm{alt}}(x,y)&=h(x,y)+h(y,t)+h(t,x).
\end{aligned}
\]
By the definition of $S_{A,B,C}$, we have
\[
\begin{aligned}
 S_{A,B,C}-S_{B,A,C}
 ={}&h_{\mathrm{alt}}(x,y)(z^C+w^C)-h_{\mathrm{alt}}(y,z)(x^C+w^C).
\end{aligned}
\]
By the uniqueness in
Proposition~\ref{prop:four-variable-representation},
we have
\[
 R_{S_{A,B,C}-S_{B,A,C}}(x,y,z,w)
 =h_{\mathrm{alt}}(x,y)(z^C+w^C).
\]
Thus, by Lemma~\ref{lem:binary-polynomial-generation}(3),
for every $h_C\in\mathcal A_{D-C}$ there exists
$Q\in\mathcal G_{2n}^+$ such that
\[
 R_Q(x,y,z,w)=h_C(x,y)(z^C+w^C).
\]
Since $R_Q\in\mathcal A_{D-C}(z^C+w^C)$,
it satisfies the third identity in
\eqref{eq:cyclic-kernel-conditions}.
Hence $\mathcal N_D(Q)=0$.
This proves the desired surjectivity. 
\end{proof}

\paragraph{The image of $\mathcal N_D$.}
We work in the coordinates
\[
 (x,y,z,w)=(a+b,c-a,a-b,-a-c).
\]
Let $\mathscr O_D$ be the space of symmetric homogeneous
polynomials of degree $D$ in $a,b,c$ which are odd in
each variable. For $H\in\mathbb Q[a,b,c]_D$, denote by
$H_{\mathrm{odd}}$ the part of $H$ odd in each variable, i.e.,
\[
 H_{\mathrm{odd}}(a,b,c)
 :=\frac{1}{8}
 \sum_{\epsilon_1,\epsilon_2,\epsilon_3\in\{\pm1\}}
 \epsilon_1\epsilon_2\epsilon_3
 H(\epsilon_1a,\epsilon_2b,\epsilon_3c).
\]
Define the projection
\[
 \Pi_D:\mathbb Q[a,b,c]_D\longrightarrow\mathscr O_D
\]
by
\[
 \Pi_D(H)(a,b,c)
 :=\frac{1}{6}\sum_{\sigma\in S_3}
 H_{\mathrm{odd}}(\sigma(a,b,c)).
\]
\begin{lemma}
\label{lem:cyclic-projection-formula}
For every $P\in\mathcal F_{2n}$, we have
\[
 \mathcal N_D(P)
 =-3\Pi_D(P(c-a,a+b,a-b)),\qquad
 \mathcal N_D(P)(1,1,1)=0.
\]
\end{lemma}

\begin{proof}
Write $\widetilde P$ as in \eqref{eq:Fay-normal-form} and put
\[
 H(a,b,c)=P(c-a,a+b,a-b).
\]
By \eqref{eq:FSh-shuffle},
\eqref{eq:Fay-normal-form} and
\eqref{eq:four-variable-inverse}, we have
\[
\begin{aligned}
 2R_P
 &=Q(a,b,c)-Q(a,c,b)-H(a,b,c)-H(a,-b,-c),\\
 H(a,b,c)+H(a,-b,c)&=-\widetilde P(a,b,c).
\end{aligned}
\]
Taking the even part in $c$ of the second identity,
we obtain
\[
\begin{aligned}
 &\frac12\bigl\{
 H(a,b,c)+H(a,-b,c)+H(a,b,-c)+H(a,-b,-c)
 \bigr\}=Q(b,c,a)+Q(c,b,a).
\end{aligned}
\]
Since $D$ is odd, the definition of $H_{\mathrm{odd}}$
gives
\[
\begin{aligned}
 &H(a,b,c)+H(a,-b,-c)-2H_{\mathrm{odd}}=Q(b,c,a)+Q(c,b,a).
\end{aligned}
\]
Substituting this into the expression for $2R_P$,
we obtain
\[
\begin{aligned}
 2R_P
 &=\widetilde P(a,b,c)-Q(a,c,b)-2H_{\mathrm{odd}}\\
 &=Q(a,b,c)-Q(b,c,a)-Q(c,b,a)-Q(a,c,b)-2H_{\mathrm{odd}}.
\end{aligned}
\]
In the coordinates $a,b,c$, we have
\[
 T(a,b,c)=(c,-a,-b),\qquad
 T^2(a,b,c)=(-b,-c,a).
\]
By the parity of $Q$ and $H_{\mathrm{odd}}$, we have
\[
\begin{aligned}
 2R_P\circ T
 &=-Q(c,a,b)-Q(a,b,c)-Q(b,a,c)+Q(c,b,a)-2H_{\mathrm{odd}}(c,a,b),\\
 2R_P\circ T^2
 &=Q(b,c,a)+Q(c,a,b)+Q(a,c,b)+Q(b,a,c)-2H_{\mathrm{odd}}(b,c,a).
\end{aligned}
\]
Hence
\[
\begin{aligned}
 \mathcal N_D(P)
 &=R_P+R_P\circ T+R_P\circ T^2\\
 &=-H_{\mathrm{odd}}(a,b,c)-H_{\mathrm{odd}}(b,c,a)
   -H_{\mathrm{odd}}(c,a,b).
\end{aligned}
\]
On the other hand, by \eqref{eq:Fay-normal-form}, we have
\[
\begin{aligned}
 H(a,b,c)
 &=Q\left(
 \frac{c-b}{2},\frac{b+c}{2}-a,\frac{b+c}{2}+a
 \right)\\
 &\quad-Q\left(
 \frac{b+c}{2}-a,\frac{b+c}{2}+a,\frac{c-b}{2}
 \right)\\
 &\quad-Q\left(
 \frac{b+c}{2}+a,\frac{b+c}{2}-a,\frac{c-b}{2}
 \right).
\end{aligned}
\]
Since $Q$ is even in its first variable, the first term
is symmetric in $b,c$.
The remaining two terms are interchanged by $a\mapsto-a$,
so their sum is even in $a$.
Thus $H_{\mathrm{odd}}$ is symmetric in $b,c$.
By the definition of $\Pi_D$, we obtain
\[
 \mathcal N_D(P)=-3\Pi_D(H).
\]

Finally, by \eqref{eq:FSh-shuffle},
\eqref{eq:FSh-Fay} and \eqref{eq:FSh-reversal}, we have
\[
\begin{aligned}
 P(0,2,0)&=-2P(2,0,0),\\
 P(2,0,-2)&=0,\\
 P(2,-2,0)&=3P(2,0,0).
\end{aligned}
\]
By the definition of $H_{\mathrm{odd}}$ and the oddness of $D$,
we have
\[
\begin{aligned}
 4H_{\mathrm{odd}}(1,1,1)
 &=P(0,2,0)-P(2,0,-2)-P(0,0,2)+P(2,-2,0)
 =0.
\end{aligned}
\]
Therefore $\mathcal N_D(P)(1,1,1)=0$.
\end{proof}

Put
\[
 \xi_1=a+b,\qquad \xi_2=a+c,\qquad \xi_3=b+c-2a,
\]
and let $\mathscr U_D$ be the space of homogeneous
polynomials of degree $D$ in $\xi_1,\xi_2,\xi_3$
which are odd in each variable.

\begin{proposition}
\label{prop:cyclic-image}
We have
\[
 \mathcal N_D(\mathcal G_{2n}^+)=\Pi_D(\mathscr U_D).
\]
\end{proposition}

\begin{proof}
We first calculate $\mathcal N_D(S_{A,B,C})$
for even $A,B\geq0$ and odd $C\geq1$ with $A+B+C=D$.
Write $\equiv$ for equality modulo $\ker\Pi_D$, and put
\[
 F=F_{B,C},\qquad (x,y,z)=(c-a,a+b,a-b).
\]
By Lemma~\ref{lem:binary-polynomial-generation}(1),
we have
\[
 F(y,x)=-F(x,y),\qquad
 F(x,y)=F(-x-y,y)-F(-x-y,x).
\]
By the definition of $\mathcal T_A$, we have
\[
\begin{aligned}
 S_{A,B,C}(x,y,z)
 ={}&x^A\{F(y,z)-F(x+y,z)\}\\
 &+y^A\{F(x+y,z)-F(x,y+z)\}\\
 &+z^A\{F(x,y+z)-F(x,y)\}.
\end{aligned}
\]
The projection $\Pi_D$ is invariant under permutations
of $a,b,c$ and changes sign under a sign change in one
of these variables.
Thus, by $b\mapsto-b$ and $y+z=2a$, we obtain
\[
\begin{aligned}
 S_{A,B,C}(x,y,z)
 \equiv{}&x^A\{F(y,z)-F(x+y,z)\}\\
 &+y^A\{F(x+y,z)+F(x,z)-2F(x,2a)\}.
\end{aligned}
\]
By $(a,b,c)\mapsto(b,a,-c)$, we have
\[
 y^AF(x+y,z)\equiv y^AF(x,z).
\]
Moreover, by $(a,b,c)\mapsto(a,c,-b)$
and the above identities for $F$, we obtain
\[
\begin{aligned}
 x^AF(x+y,z)
 &\equiv-y^AF(c-b,a-c)\\
 &=-y^A\{F(x,z)+F(c-b,b-a)\}\\
 &\equiv-2y^AF(x,z),\\
 x^AF(y,z)
 &\equiv-y^AF(a+c,a-c)\\
 &=-y^A\{F(-2a,a-c)-F(-2a,a+c)\}\\
 &\equiv-2y^AF(x,2a),
\end{aligned}
\]
where the last congruences follow from
$a\leftrightarrow b$ and $c\mapsto-c$, respectively.
Consequently,
\[
 S_{A,B,C}(x,y,z)
 \equiv4y^A\{F(x,z)-F(x,2a)\}.
\]

By the definition of $F_{B,C}$, we have
\[
\begin{aligned}
 y^A\{F(x,z)-F(x,2a)\}
 &\equiv y^Ax^B
 \{z^C-(x+z)^C-(2a)^C+(x+2a)^C\}\\
 &\equiv-\xi_1^A\xi_2^BK_C,
\end{aligned}
\]
where
\[
 K_C=(a-c)^C+(a-b)^C+(b+c)^C-(2a)^C.
\]
Here the first congruence follows from the fact that
\[
 y^Az^B\{x^C-(x+z)^C\},\qquad
 y^A(2a)^B\{x^C-(x+2a)^C\}
\]
are antisymmetric in $a,b$ and even in $c$,
respectively, and the second follows from $c\mapsto-c$.
Thus, by Lemma~\ref{lem:cyclic-projection-formula},
we obtain
\begin{equation}
\label{eq:cyclic-Eisenstein-formula}
 \mathcal N_D(S_{A,B,C})
 =12\Pi_D(\xi_1^A\xi_2^BK_C).
\end{equation}

It remains to show that the polynomials
$\xi_1^A\xi_2^BK_C$ span $\mathscr U_D$.
In the coordinates $\xi_1,\xi_2,\xi_3$, we have
\[
\begin{aligned}
 2^CK_C
 ={}&(\xi_3+\xi_1+\xi_2)^C
     +(\xi_3-\xi_1-\xi_2)^C\\
 &-(\xi_3+\xi_1-\xi_2)^C
     -(\xi_3-\xi_1+\xi_2)^C\\
 ={}&4\sum_{\substack{i+j+k=C\\i,j,k\text{ odd}}}
 \binom{C}{i,j,k}\xi_1^i\xi_2^j\xi_3^k.
\end{aligned}
\]
In particular, $K_C$ is odd in each variable.
Moreover, for $C\geq3$, we have
\[
\begin{aligned}
 2^C\xi_1^A\xi_2^BK_C
 ={}&4C(C-1)\xi_1^{A+1}\xi_2^{B+1}\xi_3^{C-2}\\
 &+\text{terms of smaller degree in }\xi_3.
\end{aligned}
\]
Every monomial $\xi_1^i\xi_2^j\xi_3^k$ in $\mathscr U_D$
can be written uniquely as
$\xi_1^{A+1}\xi_2^{B+1}\xi_3^{C-2}$
by taking $(A,B,C)=(i-1,j-1,k+2)$.
Hence, by induction on the degree in $\xi_3$,
the polynomials $\xi_1^A\xi_2^BK_C$ span $\mathscr U_D$.
The assertion follows from \eqref{eq:cyclic-Eisenstein-formula}.
\end{proof}

By Lemma~\ref{lem:cyclic-projection-formula} and
Proposition~\ref{prop:cyclic-image}, we have
\begin{equation}
\label{eq:cyclic-image-inclusions}
 \Pi_D(\mathscr U_D)
 =\mathcal N_D(\mathcal G_{2n}^+)
 \subseteq\mathcal N_D(\mathcal F_{2n})
 \subseteq\{g\in\mathscr O_D\mid g(1,1,1)=0\}.
\end{equation}
We next show that all these inclusions are equalities.
For this purpose, we prepare the following lemma.

\begin{lemma}
\label{thm:symmetric-polynomial-equation}
The subspace of $\mathscr O_D$ consisting of polynomials
$g$ for which
\[
 f(x,y,z):=g(x+y,x+z,y+z)
\]
satisfies
\begin{equation}
\label{eq:symmetric-polynomial-equation}
 f(x,y,z)=f(x,y-x,z)+f(y,x-y,z)+f(x+z,y+z,-z)
\end{equation}
has dimension at most one.
\end{lemma}

\begin{proof}
We show that the linear map
\[
 f\longmapsto[\epsilon]f(y,-y+\epsilon,z)
\]
is injective on the solution space and has image
contained in $\mathbb Q(y^{D-1}-z^{D-1})$.
For a nonzero solution $f$, write
\[
\begin{aligned}
 f(y,-y+\epsilon,z)
 &=\epsilon^\nu K(y,z)+O(\epsilon^{\nu+1}),\\
 f(x,y,z)&=x^mH(y,z)+O(x^{m+1}),
\end{aligned}
\]
where $K,H\neq0$.
Since
\[
 f(y,-y+\epsilon,z)
 =g(\epsilon,y+z,z-y+\epsilon),
\]
the symmetry and parity of $g$ imply that $\nu$ is odd and
\[
 K(-y,z)=K(y,-z)=K(y,z),\qquad
 K(z,y)=-K(y,z).
\]
Moreover, $H$ is symmetric in $y,z$ and has positive
degree, since $(xyz)^m$ divides $f$.

By \eqref{eq:symmetric-polynomial-equation}, we have
\[
\begin{aligned}
 x^{m+1}\partial_yH(y,z)+O(x^{m+2})
 &=f(x,y,z)-f(x,y-x,z)\\
 &=f(y,x-y,z)+f(x+z,y+z,-z)\\
 &=x^\nu\{K(y,z)-K(y+z,z)\}+O(x^{\nu+1}),
\end{aligned}
\]
where the last equality follows from the symmetry of $f$
and the fact that $\nu$ is odd.
Since $H$ is symmetric and has positive degree,
we have $\partial_yH\neq0$.
Moreover, if $K(y,z)=K(y+z,z)$, then $K$ is independent
of $y$, and hence $K=0$ by its antisymmetry.
Thus, comparing the lowest powers of $x$, we obtain
\[
 \nu=m+1,\qquad
 \partial_yH(y,z)=K(y,z)-K(y+z,z).
\]

By the symmetry of $H$, we also have
\[
 \partial_zH(y,z)=K(z,y)-K(y+z,y).
\]
Put $L=(\partial_1+\partial_2)K$.
Differentiating the two expressions for $\partial_yH$
and $\partial_zH$, we obtain
\[
\begin{aligned}
 \partial_z\partial_yH(y,z)
 &=\partial_2K(y,z)-L(y+z,z),\\
 \partial_y\partial_zH(y,z)
 &=\partial_2K(z,y)-L(y+z,y).
\end{aligned}
\]
Since $\partial_z\partial_yH=\partial_y\partial_zH$
and $\partial_2K(z,y)=-\partial_1K(y,z)$, we obtain
\[
 L(y,z)=L(y+z,z)-L(y+z,y).
\]
Applying this identity at $(y-z,z)$ and $(y,-z)$
and using the antisymmetry of $L$, we obtain
\[
 L(y,z)-L(y,-z)
 =L(y-z,z)-L(y-z,-z).
\]
Since $K$ is even in each variable, this gives
\[
 \partial_2K(y,z)=\partial_2K(y-z,z).
\]
Thus $\partial_2K(y,z)$ is independent of $y$.
By homogeneity and antisymmetry, we have
\[
 K(y,z)=c(y^{D-\nu}-z^{D-\nu}),
 \qquad c\neq0.
\]

If $\nu>1$, then $z^{\nu-1}$ divides $f$ by symmetry
and the equality $m=\nu-1$, and hence divides $K$,
a contradiction.
Therefore $\nu=1$, and
\[
 [\epsilon]f(y,-y+\epsilon,z)
 =c(y^{D-1}-z^{D-1}),
 \qquad c\neq0.
\]
This proves the assertion.
\end{proof}

\begin{proposition}
\label{prop:cyclic-image-codimension}
We have
\[
 \Pi_D(\mathscr U_D)
 =\{g\in\mathscr O_D\mid g(1,1,1)=0\}.
\]
\end{proposition}

\begin{proof}
By \eqref{eq:cyclic-image-inclusions}, it suffices to show
that $\Pi_D(\mathscr U_D)$ has codimension at most one in $\mathscr O_D$.
Consider the inner product
\[
 \langle F,G\rangle
 :=F(\partial_a,\partial_b,\partial_c)
 G(a,b,c)\big|_{a=b=c=0}
\]
on $\mathbb Q[a,b,c]_D$.
Since the inner product is invariant under permutations
and sign changes of the variables, $\Pi_D$ is self-adjoint.
Thus $g\in\mathscr O_D$ is orthogonal to
$\Pi_D(\mathscr U_D)$ if and only if
\[
 \langle\xi_1^i\xi_2^j\xi_3^k,g\rangle=0
 \qquad(i,j,k\text{ odd},\ i+j+k=D).
\]
Put $f(x,y,z)=g(x+y,x+z,y+z)$.
By the definitions of $\xi_1,\xi_2,\xi_3$, we have
\[
\begin{aligned}
 \langle\xi_1^i\xi_2^j\xi_3^k,g\rangle
 &=i!j!k![x^iy^jz^k]g(x+y-2z,x+z,y+z)\\
 &=i!j!k![x^iy^jz^k]f(x-z,y-z,2z).
\end{aligned}
\]
Thus the orthogonality condition is equivalent to
\[
 \bigl(f(x-z,y-z,2z)\bigr)_{\mathrm{odd}}=0.
\]
Since $D$ is odd, this is equivalent to
\[
\begin{aligned}
 f(x-z,y-z,2z)
 ={}&f(-x-z,y-z,2z)+f(x-z,-y-z,2z)+f(x+z,y+z,-2z).
\end{aligned}
\]
Replacing $(x,y,z)$ by $(x+z/2,y+z/2,z/2)$, we obtain
\[
 f(x,y,z)
 =f(-x-z,y,z)+f(x,-y-z,z)+f(x+z,y+z,-z).
\]
Since $g$ is symmetric and odd in each variable,
$f$ is invariant under permutations of $x,y,z,-x-y-z$.
In particular,
\[
 f(-x-z,y,z)=f(y,x-y,z),\qquad
 f(x,-y-z,z)=f(x,y-x,z).
\]
Hence the orthogonality condition is equivalent to
\eqref{eq:symmetric-polynomial-equation}.
Since the map $g\mapsto f$ is injective,
Lemma~\ref{thm:symmetric-polynomial-equation} gives
\[
 \dim\Pi_D(\mathscr U_D)\geq\dim\mathscr O_D-1.
\]
On the other hand, the polynomial
$abc(a^2+b^2+c^2)^{(D-3)/2}$ belongs to $\mathscr O_D$
and does not vanish at $(1,1,1)$.
Thus
\[
 \dim\{g\in\mathscr O_D\mid g(1,1,1)=0\}
 =\dim\mathscr O_D-1.
\]
\end{proof}

{
Proposition~\ref{prop:cyclic-image-codimension} and
\eqref{eq:cyclic-image-inclusions} give
$\mathcal N_D(\mathcal G_{2n}^+)=\mathcal N_D(\mathcal F_{2n})$.
Thus the right vertical map in \eqref{diag:cyclic} is surjective.
The left vertical map is surjective by Proposition~\ref{prop:cyclic-kernel},
so $\mathcal G_{2n}^+=\mathcal F_{2n}$.
}
\subsection{Proof of the dimension formula}
\label{subsec:dimension-formula}
\begin{proof}[Proof of Theorem~\ref{thm:all-even-closed-dimension}]
The cases $n=0,1,2$ were proved in
Subsection~\ref{subsec:space-Gw}.
Suppose $n\geq3$.
By Subsection~\ref{subsec:polynomial-part}, we have
$\mathcal G_{2n}^+=\mathcal F_{2n}$.
Moreover, by Propositions~\ref{prop:cyclic-kernel} and
\ref{prop:cyclic-image-codimension}, together with
\eqref{eq:cyclic-image-inclusions}, we have
\[
\begin{aligned}
 \dim\mathcal F_{2n}
 &=\dim\ker\mathcal N_D
   +\operatorname{rank}\mathcal N_D\\
 &=\dim\mathcal B_D+
 \sum_{\substack{3\leq C\leq D\\C\text{ odd}}}
 \dim\mathcal A_{D-C}+\dim\mathscr O_D-1.
\end{aligned}
\]
{
Let $P\in\mathrm{FSh}_3(2n)$. By
Proposition~\ref{thm:length-three-full-residue}, there exists
$Q\in\mathcal G_{2n}$ with $h_Q=h_P$. Then
$P-Q\in\mathcal F_{2n}=\mathcal G_{2n}^+$, so $P\in\mathcal G_{2n}$.
This proves $\mathcal G_{2n}=\mathrm{FSh}_3(2n)$.
}
Hence, by \eqref{eq:B-FSh} and
Proposition~\ref{prop:length-three-eisenstein-bound},
\[
\begin{aligned}
 D_{2n}^3
 &=\dim\mathrm{FSh}_3(2n)\\
 &=\dim\mathcal F_{2n}
   +\left\lceil\frac{4n}{3}\right\rceil.
\end{aligned}
\]

It remains to compute $\dim\mathcal F_{2n}$.
Put $k=n-3$, so $D=2k+3$.
By Lemmas~\ref{lem:S3-dimensions} and
\ref{lem:binary-polynomial-generation},
\[
 \dim\mathcal B_{2k+3}
 =\left\lfloor\frac{2k+5}{3}\right\rfloor,
 \qquad
 \dim\mathcal A_{2j}
 =\left\lfloor\frac j3\right\rfloor.
\]
Moreover,
\[
 \mathscr O_{2k+3}
 =abc\cdot\mathbb Q[a^2,b^2,c^2]^{S_3}_k.
\]
Thus
\[
\begin{aligned}
 \sum_{k\geq0}\dim\mathcal F_{2k+6}\,\upsilon^k
 &=\frac{\upsilon+\upsilon^2}
 {(1-\upsilon)(1-\upsilon^3)}
  +\frac{\upsilon^3}{(1-\upsilon)^2(1-\upsilon^3)}\\
 &\quad+\frac1{(1-\upsilon)(1-\upsilon^2)(1-\upsilon^3)}\\
 &=\frac1{(1-\upsilon)^2(1-\upsilon^2)}.
\end{aligned}
\]
Comparing coefficients gives
\[
 \dim\mathcal F_{2n}
 =\sum_{j=0}^{\lfloor k/2\rfloor}(k-2j+1)
 =\left\lfloor\frac{(n-1)^2}{4}\right\rfloor.
\]
Consequently,
\[
 D_{2n}^3
 =\left\lfloor\frac{(n-1)^2}{4}\right\rfloor
  +\left\lceil\frac{4n}{3}\right\rceil,
\]
as desired.
\end{proof}

{
\renewcommand{\addtocontents}[2]{}
\section*{Acknowledgements}
The author thanks J.~Cao for informing the author of his independent
work with Y.~Li and J.~Zhou and for coordinating the simultaneous
posting.
}

{
\renewcommand{\addtocontents}[2]{}
\section*{Declaration of AI Use}
During the course of this research and the preparation of the manuscript,
the author used ChatGPT (OpenAI) to explore mathematical ideas, check
computations, and improve the exposition. In particular, discussions
with ChatGPT helped the author develop the argument involving the residue map
in the proof of $\mathcal G_{2n}=\mathrm{FSh}_3(2n)$
(see Subsection~\ref{subsec:residue}).
The author takes full responsibility for the final manuscript.
}

\bibliographystyle{amsalpha}
{
\bibliography{reference}
}
\end{document}